\documentclass[11pt]{article}
\usepackage[top=2.8cm, bottom=2.8cm, left=2.8cm, right=2.8cm]{geometry}
\usepackage{fancyhdr}
\renewcommand{\geq}{\geqslant}
\renewcommand{\leq}{\leqslant}
\renewcommand{\emptyset}{\varnothing}

\newcommand{\bd}{\dim_{\mathrm{B}}}
\newcommand{\ubd}{\overline{\dim}_{\mathrm{B}}}
\newcommand{\lbd}{\underline{\dim}_{\mathrm{B}}}

\renewenvironment{abstract}
{\noindent\textbf{Abstract:}\ignorespaces} 
{\par} 
\usepackage{graphicx} 
\usepackage{subcaption}   
\usepackage{amsfonts}
\usepackage{amsmath,verbatim}
\allowdisplaybreaks
\usepackage{cite}
\usepackage{amsthm}
\allowdisplaybreaks
\newtheorem{theorem}{Theorem}[section]
\newtheorem{definition}[theorem]{Definition}
\newtheorem{lemma}[theorem]{Lemma}
\newtheorem{corollary}[theorem]{Corollary}

\numberwithin{equation}{section}
\theoremstyle{remark}
\theoremstyle{plain}   
\newtheorem{assumption}{Assumption}

\usepackage{listings}
\usepackage{hyperref}
\hypersetup{
	colorlinks = true,
	citecolor  = red,
	linkcolor  = red,
	urlcolor   = magenta
}
\usepackage{xcolor} 
\usepackage{amssymb}
\usepackage{titlesec}
\titleformat{\section}[block]{\centering}{\thesection}{1em}{}
\titleformat{\subsection}[block] 
{\normalfont\bfseries} 
{\thesubsection} 
{0.5em} 
{} 
\titlespacing*{\subsection}{0pt}{3ex}{0.5em} 
\makeatletter
\renewcommand{\@maketitle}{%
	\thispagestyle{empty}%
	\begin{center}
		{\large\bfseries \@title \par} 
		\vspace{1em} 
		{\small \@author \par} 
		\vspace{0.2em} 
		{\footnotesize \@date \par} 
	\end{center}
}
\makeatother
\begin{document}
	\thispagestyle{empty}
	\begin{center}
		{\Large\bfseries Box dimensions of dynamical  orbital sets\\ in nonlinear non-conformal settings \par}
		\vspace{1em}
		{\normalsize Jonathan M. Fraser \& Yunlong Xu\footnote{JMF was  financially supported by   an \emph{EPSRC Open Fellowship} (EP/Z533440/1) and a \emph{Leverhulme Trust Research Project Grant} (RPG-2023-281). YX was financially supported by the Chinese Scholarship Council.} \par}
		\vspace{0.2em}
		{\normalsize University of St Andrews \par}
		\vspace{0.2em}
		{\normalsize \texttt{jmf32@st-andrews.ac.uk \& yx71@st-andrews.ac.uk} \par}
	\end{center}
	
	\vspace{1.5em}
	\begin{abstract} 
\,  We consider the upper box dimensions of dynamical orbital sets.  Such orbital sets  are given by the (appropriately defined) orbit of a fixed compact set $C$ under the action of a given dynamical system.  When the underlying dynamics is conformal, the situation is now quite well-understood, with key examples including (conformal) iterated function system,  Kleinian group actions or rational maps.  The purpose of this paper is to go beyond the conformal setting and consider two archetypal examples of nonlinear non-conformal dynamical systems:~parabolic Cantor sets and hyperbolic carpets.  In both settings we establish a formula for the upper box dimension of the orbital set under some appropriate assumptions, which we show cannot be removed in general.  For example, in the setting of parabolic Cantor sets we require the initial set $C$ to be bounded away from the parabolic fixed points.  By using some ideas from Diophantine approximation we show that this is necessary by constructing an example of a parabolic IFS satisfying the strong separation condition but for which the `expected formula' fails.
	\end{abstract}
	
	\vspace{1em}
	\tableofcontents
	\section{\textbf{Introduction}}

\begin{figure}[htp]
		\centering

		\begin{subfigure}[t]{0.323\textwidth}
			\includegraphics[width=\linewidth]{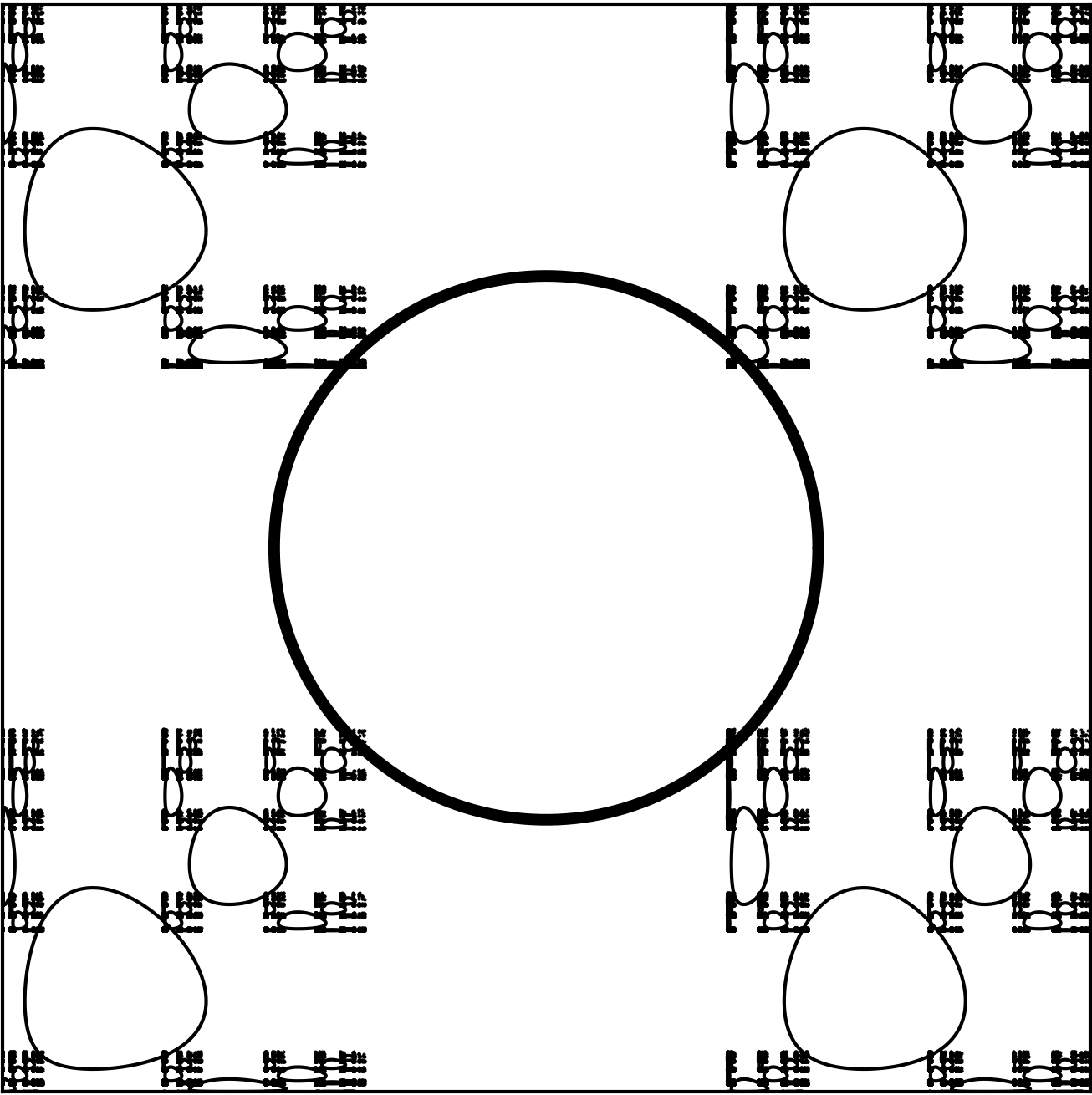}
		\end{subfigure}
		\hfill
		\begin{subfigure}[t]{0.325\textwidth}
			\includegraphics[width=\linewidth]{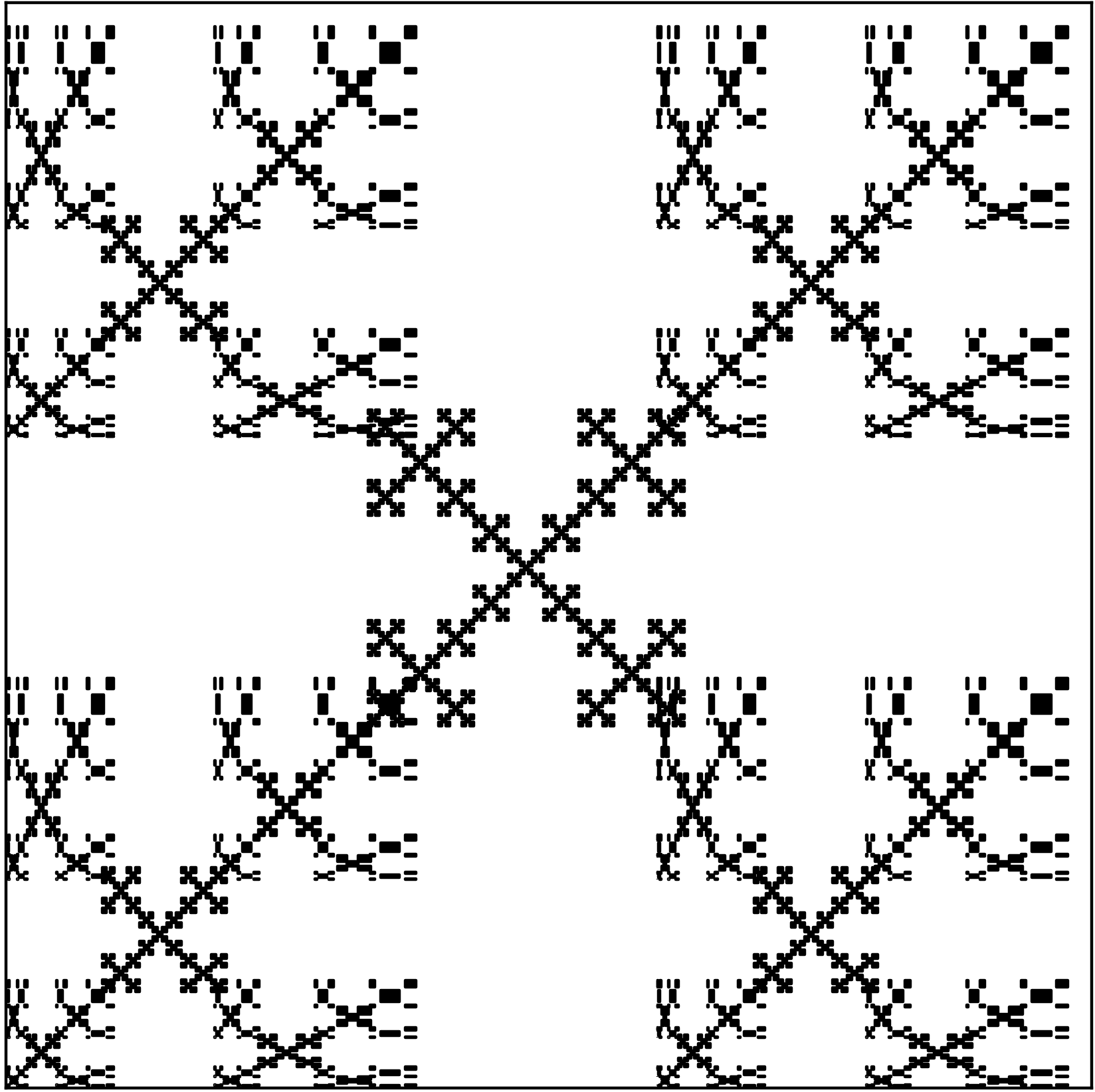}
		\end{subfigure}
		\hspace{0pt}
		\begin{subfigure}[t]{0.326\textwidth}
			\includegraphics[width=\linewidth]{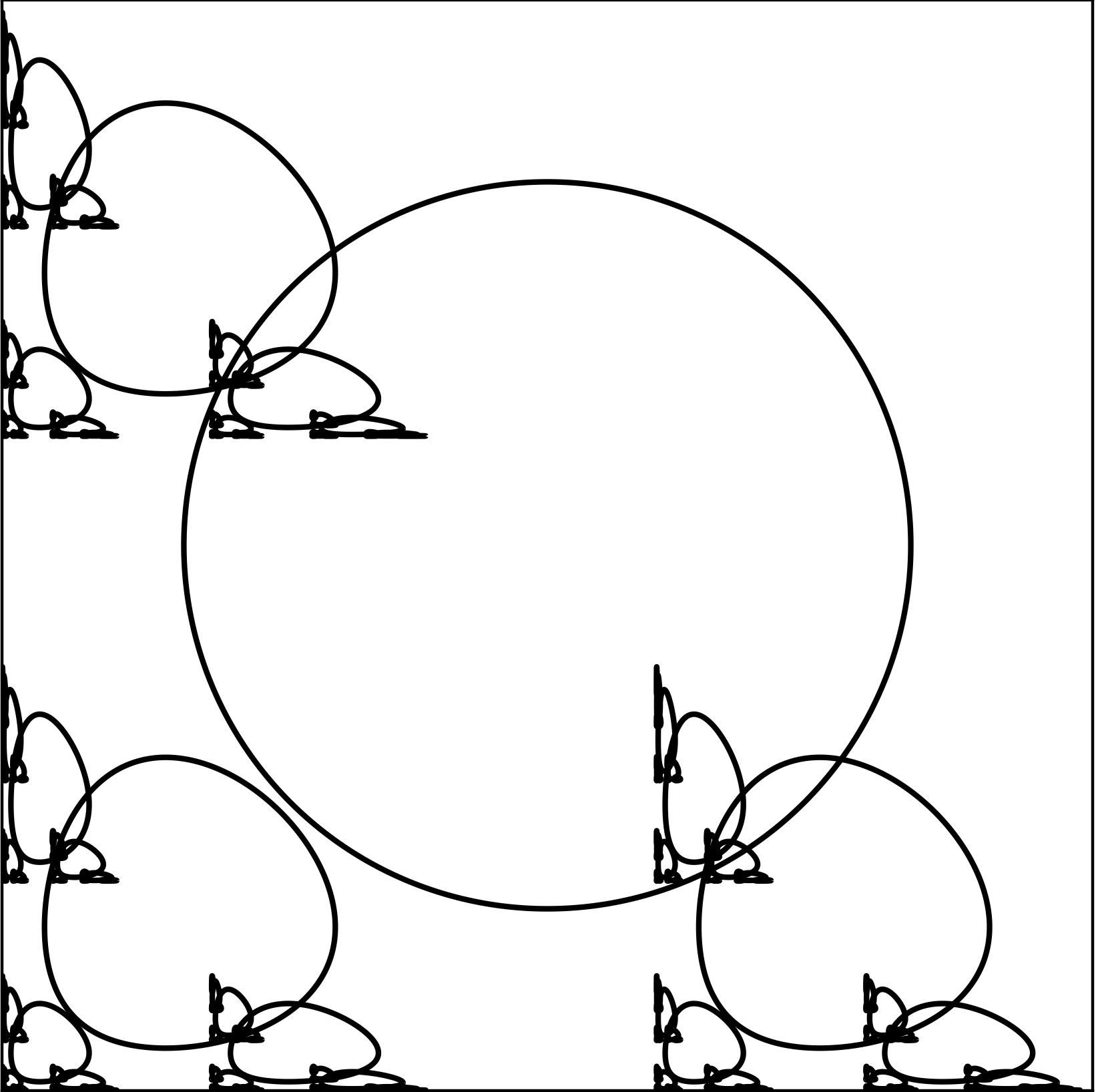}
	\end{subfigure}
	
	\caption{\emph{Three nonlinear non-conformal orbital sets.} These examples are inhomogeneous hyperbolic carpets of the type considered in this paper. On the left  the orbital set is generated by four nonlinear non-conformal maps and the condensation set $C$ is a central circle.  In the centre   $C$ is a self-similar set (a Vicsek fractal) and on the right the IFS has three maps and $C$ is again a circle.}
	\label{fig:1}
	\end{figure}

Simple dynamical systems often give rise to beautiful fractal invariant sets.  Key examples include, attractors of iterated function systems such as self-similar or self-affine sets, limit sets of Kleinian groups, and Julia sets of rational maps.  A central problem is to understand how the dynamics of the underlying system determines the   dimensions of the associated fractal.  This dynamical information is often captured by pressure functions, and this will be a central theme of this paper. Orbital sets, or inhomogeneous attractors,  are a variant of the classical dynamically defined fractals described above  and provide another natural way to construct interesting fractal objects in dynamical settings.    One fixes a compact set $C$ (the condensation set), which is usually not dynamically generated, and then drags it towards the dynamically invariant set by taking an appropriately defined orbit.  This produces a set, the orbital set  $\mathcal{O}$, which shares both the dynamical features of the underlying system and also geometric features of $C$, see Figure \ref{fig:1}.  It is then natural to expect that the dimensions of the orbital set will depend on the dynamical system (e.g.~on the pressure function) but also on the condensation set.  This gives rise to many interesting questions with some surprisingly subtle answers, see for example Theorem \ref{examplethm} below.

 In this paper, we will focus on iterated function systems (IFSs), where our orbital set is an inhomogeneous attractor of the type introduced by Barnsley and Demko in the 1980s \cite{ref13}.  Our main results, Theorems \ref{thm 2.7} and \ref{thm4.1}, provide formulae for the upper box dimensions of certain inhomogeneous parabolic Cantor sets and inhomogeneous hyperbolic carpets, respectively.  Inhomogeneous iterated function systems provide a natural way of combining the geometry generated by an IFS with an additional compact set, and have applications in image compression, among other things.   The resulting inhomogeneous attractors  have since been studied extensively with particular attention given to their geometric and dimensional properties. In particular, a fundamental question is how the dimension of an inhomogeneous attractor depends on the corresponding homogeneous attractor and on the condensation set. We refer to \cite{olsen, ref20} and the references therein for further developments and examples.

	We briefly recall the inhomogeneous IFS model in the hyperbolic setting. Throughout this paper, we assume that our IFSs consist of finitely many maps. Consider an IFS $ \mathcal{S}=\left\lbrace S_{i} \right\rbrace_{i\in\mathcal{I}}  $, where each function $ S_{i} $ maps a fixed compact subset $X$ of Euclidean space into itself and is a \emph{contraction}, that is, for all distinct $x,y\in X, |S_{i}(x)-S_{i}(y)|\leq \rho|x-y|$ for some constant $0<\rho<1$.  We refer the reader to \cite{ref2} for more background on classical (homogeneous hyperbolic) IFSs, including separation conditions, and basic properties.  Now fix a compact condensation set $ C \subseteq X $.  Then the associated \emph{inhomogeneous attractor} $ F_{C} $ is the unique non-empty compact set satisfying 
	$$F_{C}= \bigcup_{S\in\mathcal{S}}S( F_{C}) \cup C .$$
	When $ C $ is empty, the attractor $ F_{\emptyset} $ coincides with the usual (homogeneous) attractor of the IFS. One can also define the \textit{orbital set}, $ \mathcal{O} $, by
	$$\mathcal{O}=C\cup \bigcup_{n\in\mathbb{N}}\bigcup_{\mathbf{i}\in \mathcal{I}^{n} }S_{\mathbf{i}}( C), $$
	where $ \mathbf{i}=(i_{1},\dots,i_{n})\in\mathcal{I}^{n} $
	and observe that
	$$F_{C}=F_{\emptyset}\cup \mathcal{O}=\overline{\mathcal{O}},$$ 
	see \cite{olsen}. 	This representation is particularly useful when investigating the dimensional contribution of the condensation set to the inhomogeneous attractor. In this paper, we also consider parabolic IFSs acting on $X$.  Here we weaken the assumption that each map $S_i$ is a contraction and instead require it to be merely \textit{contractive}, that is, for all distinct $x,y\in X, |S_{i}(x)-S_{i}(y)|<|x-y|.$  In particular, a contraction mapping is contractive but a contractive mapping is not necessarily a contraction.  For this reason, we highlight that the existence, uniqueness and structural results described above in the classical (hyperbolic)  setting also hold in the contractive  (parabolic) setting, where one, for example,  replaces the use of the contraction mapping theorem with   the Edelstein Fixed Point Theorem, see \cite[Theorem 1]{ref8}.  In particular, for an IFS of contractive maps, it still holds that there is a unique  non-empty compact set $F_{C}$ such that 
	$$F_{C}=C\cup\bigcup_{i\in\mathcal{I}}S_{i}(F_{C}).$$
	If $C$ is empty, we obtain the homogeneous attractor of the contractive IFS.   Further, in the case when $C$ is non-empty, then 
\[
F_{C}=F_{\emptyset}\cup \mathcal{O}=\overline{\mathcal{O}}.
\]
	These  inhomogeneous  attractors are often fractal and it is natural to study their dimensions. We recall the definitions we  use here, referring the reader to \cite{ref2} for more background.
	\begin{definition}
		Let $ A $ be a non-empty bounded subset of   Euclidean space.
		\\
		(a) For   $ \delta>0 $, let $ N_{\delta}\left( A \right)  $ be the minimal number of open sets of diameter at most $ \delta $ required to cover  $ A. $ The \textit{upper box dimension} and the \textit{lower box dimension} of $ A $ are defined by
		$$\overline{\dim}_{\mathrm{B}}A= \limsup_{\delta\rightarrow 0}\dfrac{\log N_{\delta}( A ) }{-\log \delta}$$
		and
		$$\underline{\dim}_{\mathrm{B}}A= \liminf_{\delta\rightarrow 0}\dfrac{\log N_{\delta}( A ) }{-\log \delta} $$respectively.
		When $ \overline{\dim}_{\mathrm{B}}A $ and $\underline{\dim}_{\mathrm{B}}A  $ coincide, we call the common value the \textit{box dimension} of $ A $ and denote it by $ \dim_{\mathrm{B}}A .$
		\\
		(b) The Hausdorff dimension of A is defined by
		$$\dim_{\mathrm{H}}A= \inf\left\lbrace s \geq 0:
		\forall \varepsilon>0, ~\exists \left\lbrace U_{i} \right\rbrace_{i=1}^{\infty} \text{ such that }  A\subseteq \bigcup_{i=1}^{\infty}U_{i} \text{ and } \sum_{i=1}^{\infty}|U_{i}|^{s} <\varepsilon\right\rbrace . $$
	\end{definition}
	
	The decomposition $F_{C}=F_{\emptyset}\cup \mathcal{O}$ naturally raises the question of whether the dimension of the inhomogeneous attractor is always determined by the larger of the dimensions of the homogeneous attractor and the condensation set. More precisely, one may ask whether
	$$\dim F_{C}=\max\left\lbrace \dim F_{\emptyset},\dim C\right\rbrace $$
	holds. The formula above may be thought of as the  \textit{expected formula}. In fact, if $\dim$ is countably stable, monotone and does not increase under Lipschitz maps, then 
	\begin{align*}
		\max\left\lbrace \dim F_{\emptyset},\dim C\right\rbrace
		&\leq\dim F_{C}= \dim \left( F_{\emptyset}\cup \mathcal{O}\right) \\
		&=\max\left\lbrace \dim F_{\emptyset},\dim \left( C\cup \bigcup_{n\in\mathbb{N}}\bigcup_{\mathbf{i}\in \mathcal{I}^{n} }S_{\mathbf{i}}( C)\right) \right\rbrace \\
		&\leq\max\left\lbrace \dim F_{\emptyset},\dim C\right\rbrace.
	\end{align*}
	Thus, the Hausdorff dimension of the inhomogeneous attractor is completely determined by the Hausdorff dimensions of the corresponding homogeneous attractor and condensation set. However, the upper and lower box dimensions are not countably stable so that determining the box dimensions of an inhomogeneous attractor is substantially more delicate and depends on additional geometric properties of the IFS and the condensation set.  
	
Natural examples to consider include inhomogeneous self-similar, self-affine or self-conformal sets.  	For inhomogeneous self-similar sets, the expected formula for the upper box dimension is known to hold under suitable separation conditions; in particular, Fraser \cite[Corollary 2.2]{ref6} proved that it holds under the open set condition (OSC). More results in this direction can be found in \cite{ref18, kaenmaki1, kaenmaki2,olsen}. Generally speaking, the expected formula for the  upper box dimension may \textit{not} hold when the system has  overlaps, see \cite{ref18}. Furthermore, for the lower box dimension, the expected formula can fail even in the self-similar case when the OSC holds \cite{ref6, rutar}. The situation is even more subtle for inhomogeneous self-affine sets. Fraser observed that the expected formula for upper box dimension can fail in the self-affine setting, even without overlaps \cite{ref19}. Later, Burrell and Fraser \cite{ref17} established the validity of the expected formula for self-affine sets in an appropriate generic setting and recently  Wu extended this result by showing that  the upper box dimension of the inhomogeneous IFS attractor generated by $C^{1}$ maps is bounded by the maximal value of the upper box dimension of the initial set $C$ and the singularity dimension, see \cite[Theorem 1.1]{ref9}.   Burrell \cite{ref7} proved that the expected formula holds for upper box dimension for inhomogeneous self-conformal sets.    Orbital sets have also been considered in dynamical settings which are not described by an IFS.  For example,  Fraser and Xu \cite{ref11} considered the inverse iterates  of a rational map acting on the  complex plane and  showed that the expected formula holds under some natural assumptions.  In all of the above settings, the underlying dynamics have  either been conformal (self-similar sets, self-conformal sets, rational maps, Kleinian group actions) or linear (self-affine sets).  The one exception to this is the paper of Wu \cite{ref9} but there the defining IFS was strictly contracting and therefore does not apply to our results on inhomogeneous parabolic Cantor sets.  The estimates in \cite{ref9} do apply to our inhomogeneous hyperbolic carpets but they will typically be poorer estimates than those we obtain.  The reason for this is that we account for the dimension drop in the relevant projections.  In some sense, Wu's work is in the generic setting and our work on hyperbolic carpets is the exceptional case.  In particular, our results complement those of Wu. 

Throughout this paper, for $A,B \geq 0$, we write $ A\lesssim B $ if there exists a constant $ c>0 $ such that $ A\leq cB, $ and $ A\approx B $ if  $ A\gtrsim B $ and $ A\lesssim B .$

	\section{Parabolic Cantor sets}

In this section we work in the real line and move beyond the self-conformal setting by considering inhomogeneous parabolic Cantor sets, following \cite{ref10}.  This requires relaxing the classical IFS model to allow contractive maps with parabolic fixed points.  The existence of such points makes the dynamics more difficult to deal with, and will lead to some surprising examples, see Theorem \ref{examplethm}.

\subsection{Parabolic Cantor sets: definitions and assumptions}

 Consider a family of contractive   maps $ \left\lbrace S_{i}\right\rbrace_{i\in\mathcal{I}}  $ acting on the line.  To avoid trivial cases, assume that the homogeneous attractor $F_{\emptyset}$ contains at least two points and, by renormalising, we  assume that the convex hull of $F_{\emptyset}$ is the unit interval, that is, 0 and 1 are in $F_{\emptyset}$.    	 Furthermore, we assume that the  IFS satisfies the following properties:\\

\noindent 	(1) there exists a positive constant $ \alpha $ such that for all $ i\in\mathcal{I}, S_{i} $ are $ C^{1+\alpha} $ contractive maps on the unit interval.\\
	(2) for all $ i\in\mathcal{I}, S'_{i}(x)\neq0  $ for all $ x\in[0,1] $.\\
	(3) for all $ i,j\in\mathcal{I}, S_{i}((0,1)) \cap S_{j}((0,1))=\emptyset$ unless $ i=j .$\\
	(4) for all $i \in \mathcal{I}$, $|S_i'(x)| <1$ for all $x \in [0,1]$ which are not fixed by $S_i$.
\\

The interesting case for us will be when (at least) one of the maps has a parabolic fixed point.   	We say a point $ p\in [0,1] $ is a parabolic fixed point for a differentiable function $ f :[0,1]\longrightarrow\mathbb{R}$ if $ f(p)=p $ and $ |f'(p)|=1 $. Here we use left or right derivatives at the endpoints  as appropriate.    If such a point exists, then we say the IFS is parabolic and the homogeneous attractor is a \emph{parabolic Cantor set} and the   inhomogeneous attractor $F_C$ associated with a fixed compact set $C$ and a parabolic IFS is an \emph{inhomogeneous parabolic Cantor set}.  These sets are our main objects of interest in this section and our aim is to determine their upper box dimension.  

If $\bigcup_{i\in\mathcal{I}}S_{i}\left( [0,1]\right) =[0,1]$, then the parabolic Cantor set is the unit interval. Thus, it is trivial that the expected formula holds. Therefore, we assume that $\bigcup_{i\in\mathcal{I}}S_{i}([0,1])\neq[0,1]$ throughout, in which case $F_\emptyset$ is a genuine topological Cantor set.   The main assumption we will need to make is that $C$ is bounded away from the parabolic fixed points---this turns out to be necessary, see Theorem \ref{examplethm}.   To this end,  let $\mathbf{I} \subseteq [0,1]$   be a non-degenerate  closed interval whose interior is  contained in the complement of 
\[
\bigcup_{i\in\mathcal{I}}S_{i}([0,1])
\]
in $[0,1]$ but which satisfies
\[
\mathbf{I} \cap F_\emptyset \neq \emptyset.
\]
We will later assume that $C \subseteq \mathbf{I}$ and we refer to $\mathbf{I}$ as a \emph{separation interval} for the IFS.  In particular, the  images of the interior of  $\mathbf{I}$ under compositions of maps from the IFS are pairwise disjoint.  Moreover, it is straightforward to see that $\mathbf{I}$ cannot contain any fixed points of the IFS and, since $\mathbf{I} \subseteq (0,1)$, the full derivatives of all maps in the IFS are well-defined on $\mathbf{I}$ and are strictly less than 1 in absolute value.   There necessarily exists such an interval $\mathbf{I}$, and the archetypal example is when it is given by   one of connected components of the complement of 
\[
\bigcup_{i \in \mathcal{I}} S_i([0,1])
\]
in $[0,1]$,  that is, it is one of the `first level holes'. For example, consider the parabolic IFS consisting  of two maps: $S_{1}(x)=\frac{\sqrt{1+8x}-1}{4}$ and $S_{2}(x)=\frac{x+2}{3}.$ The only parabolic fixed point is 0, and we can choose the interval $\mathbf{I}$ to be  $[\frac{7}{12},\frac{2}{3}]$.   It is clear that $\frac{2}{3}$ is a point of the parabolic Cantor set.

We require one further technical assumption which depends on $\mathbf{I}$.

\begin{assumption}\label{ass1}
		For all $\mathbf{i}=(i_{1},i_{2},\cdots,i_{n})\in \mathcal{I}^{n}$, 
		
		$$\sup_{n}\sup_{\mathbf{i}\in \mathcal{I}^{n}}\sum_{k=1}^{n}|S_{i_{k+1}\cdots i_{n}}\left( \mathbf{I}\right) |^{\alpha}<\infty$$
		where $|U|$ denotes the length of an interval $U $. 
	\end{assumption}

This assumption is not very restrictive.  For example, if the defining maps are $C^2$ or $C^{1+\textup{Lip}}$, then we may take $\alpha=1$ and Assumption \ref{ass1} is automatically satisfied due to the fact that the interiors of the intervals
\[
S_{i_{k+1}\cdots i_{n}}\left( \mathbf{I}\right) 
\]
are  pairwise disjoint by the assumptions placed on $\mathbf{I}$.  In particular,  the total sum of their lengths is bounded by 1, and is thus finite.

	\subsection{Main results:~inhomogeneous parabolic Cantor sets}
	
	The following is our main result on inhomogeneous parabolic Cantor sets.  It gives a precise formula for the upper box dimension, which aligns with the `expected formula' from the conformal case.  We need two assumptions, first that the condensation set $C$ is bounded away from the parabolic fixed points, in that it is contained in a separation  interval $\mathbf{I}$, defined above.  This assumption turns out to be necessary, see Theorem \ref{examplethm}.  The second assumption is Assumption \ref{ass1} which is a mild technical assumption.  We comment on possible weakenings of these assumptions after we state the theorem.  
	
	\begin{theorem}\label{thm 2.7}
		Let $\left\lbrace S_{i}\right\rbrace_{i\in\mathcal{I}}  $  be  a parabolic IFS acting on the unit interval $ [0,1]$ with homogeneous attractor $F_\emptyset$ and  let $\mathbf{I}$ be a separation interval.  Let $C$ be a non-empty compact set contained in $\mathbf{I}.$  If Assumption \ref{ass1} holds, then
		$$\overline{\dim}_{\mathrm{B}}F_{C}=\max\left\lbrace\overline{\dim}_{\mathrm{B}}C, \dim_{\mathrm{B}}F_{\emptyset}\right\rbrace .$$
	\end{theorem}
	By  \cite[Remark 6.6]{ref10}, the box dimension of the parabolic Cantor set $F_\emptyset$ always exists and is equal to the Hausdorff dimension.  
	
It is possible to considerably weaken the assumptions in Theorem \ref{thm 2.7}, but we chose to state the above version for clarity.     In particular, suppose $C$ is contained in the $n$th level holes for some $n$, that is, $C$ is contained in (the closure of)  the complement of
\[
  \bigcup_{\mathbf{i} \in \mathcal{I}^n} S_\mathbf{i}([0,1] )
\]
in $[0,1]$. Then, since the IFS is finite, we can cover $C$ by finitely many closed intervals $\{\mathbf{I}_k\}_k$, each of which is a separation interval.  If we can further choose the intervals $\mathbf{I}_k$ to individually  satisfy Assumption \ref{ass1}, then the conclusion of Theorem \ref{thm 2.7} holds, appealing to the finite stability of upper box dimension.  This   strengthening is particularly useful when $C$ is spread across many of the holes deep in the construction of $F_\emptyset$.   We can also deal with the part of $C$ which is contained in $F_\emptyset$, since $F_\emptyset$ is invariant under the IFS.   Therefore the remaining case, which we cannot handle, is when $C$ intersects holes appearing arbitrarily deeply in the construction. Indeed, the example in Theorem \ref{examplethm} shows that the conclusion of Theorem \ref{thm 2.7} does not necessarily hold if this is the case.

	The following corollary follows immediately from Theorem \ref{thm 2.7}.
	\begin{corollary}
				Let $\left\lbrace S_{i}\right\rbrace_{i\in\mathcal{I}}  $  be  a parabolic IFS consisting of $C^{1+\textup{Lip}}$ maps  acting on the unit interval $ [0,1]$ with homogeneous attractor $F_\emptyset$.   Let $C$ consist of a single point which is not contained in $F_\emptyset$. Then
		$$\overline{\dim}_{\mathrm{B}}F_{C}=\dim_{\mathrm{B}}F_{\emptyset}=h,$$
		where $h$ is the critical exponent defined in Lemma \ref{lem 2.6}, below. 
	\end{corollary}

\begin{proof}
Since $C \cap F_\emptyset = \emptyset$, we can choose $\mathbf{I}$ to be the closure of the (unique) hole in the construction of $F_\emptyset$ which contains $C$.  Then, taking $\alpha=1$, Assumption \ref{ass1} is easily seen to be satisfied (at least for an iterate of the IFS which witnesses $\mathbf{I}$ as a hole), and applying Theorem \ref{thm 2.7} gives $\overline{\dim}_{\mathrm{B}}F_{C}=\dim_{\mathrm{B}}F_{\emptyset}$.  The fact that this common value is given by $h$ follows from Lemma \ref{lem 2.6}, below.
\end{proof}

\subsection{An example with large orbital set}

Recall that in the self-similar or self-conformal situations, the expected formula holds whenever the defining IFS satisfies the open set condition or strong separation condition, see \cite{ref7,ref6}.  In particular, the expected formula does not require the images of $C$ to have any separation at all.  In this section we show that this phenomenon does \emph{not} hold in the parabolic setting.  This example simultaneously  shows that our assumption in Theorem \ref{thm 2.7} that $C$ is bounded away from the parabolic fixed points  cannot be removed in general. 

\begin{theorem} \label{examplethm}
There exists a parabolic IFS acting on $[0,1]$ (consisting of   two real analytic maps) which satisfies the strong separation condition,  and a compact set $C\subseteq [0,1]$ such that  
\[
 \overline{\dim}_{\mathrm{B}}F_{C}>\max\left\lbrace\overline{\dim}_{\mathrm{B}}C, \dim_{\mathrm{B}}F_{\emptyset}\right\rbrace . 
\]
In particular, the expected formula fails to hold.
\end{theorem}

\begin{proof}
Let
\[
C=\{0\} \cup \left\{\frac{1}{k+\{k\phi \} }: k \in \mathbb{N} \right\}
\]
where $\{x\} \in [0,1)$ denotes the fractional part of $x$ and $\phi \in (0,1)$ is the golden ratio (any badly approximable number will suffice).  For all $k$
\[
\frac{1}{k+1} \leq \frac{1}{k+\{k\phi \}} \leq \frac{1}{k }
\]
and it is then easy to show that $\bd C = 1/2$.  Consider the parabolic IFS $\{S_1,S_2\}$ acting on $[0,1]$  where
\[
S_1(x) = \frac{x}{1+x} \qquad \text{and} \qquad S_2(x) = cx+(1-c)
\]
with $c$  chosen sufficiently small so that the attractor $F_\emptyset$ satisfies
\[
\bd F_\emptyset <2/3.
\]
In fact, as $c \to 0$, the dimension approaches 1/2.  In particular, this system satisfies the open set condition, and even the strong separation condition since  $S_1([0,1]) \cap S_2([0,1]) =\emptyset$.  The map $S_1$ has a parabolic fixed point at 0 and since $0 $ is an accumulation point of $C$, this setup fails to satisfy the assumptions of Theorem \ref{thm 2.7}.    We now show that the conclusion of Theorem \ref{thm 2.7} also fails.  First, we have seen that
\[
\max \{\bd F_\emptyset  , \ubd C \} <2/3
\]
and we now show that $\lbd F_C \geq 2/3$.  First  note that 
\[
S_1^n(x) =  \frac{x}{1+nx}
\]
and so for all $n \geq k \geq 1$ 
\[
S_1^{n-k}\left(\frac{1}{k+\{k\phi \} } \right) = \frac{1}{n+\{k\phi \} } \in \mathcal{O}.
\]
Let $ \delta \in (0,1)$ be small and consider the points above for all pairs $(k,n)$ with $k \leq n \leq \delta^{-1}$.  There are $\approx \delta^{-2}$ such points.  Consider a distinct pair $(k_1,n_1)$ and $(k_2,n_2)$ noting that at least one of $k_1 \neq k_2$ or $n_1 \neq n_2$ must hold.  Then
\[
\left\lvert \frac{1}{n_1+\{k_1\phi \} } - \frac{1}{n_2+\{k_2\phi \} }\right\rvert = \left\lvert \frac{n_1-n_2+\{k_1\phi \}-\{k_2\phi \}}{(n_1+\{k_1\phi \})  (n_2+\{k_2\phi \}) }\right\rvert  \gtrsim \delta^2  \left\lvert n_1-n_2+\{k_1\phi \}-\{k_2\phi \} \right\rvert.
\]
The right hand side above is of the form $\delta^2(m+(k_1-k_2) \phi)$ for some integer $m$.  Therefore, provided  $k_1 \neq k_2$, writing $\|x\|$ for the distance from $x$ to the nearest integer,
\[
\delta^2\left\lvert n_1-n_2+\{k_1\phi \}-\{k_2\phi \} \right\rvert  = \delta^2|m+(k_1-k_2) \phi| \geq \delta^2\| (k_1-k_2) \phi \| \gtrsim \frac{\delta^2}{|k_1-k_2|} \geq \delta^3
\]
where we used the fact that $\phi$ is badly approximable. On the other hand, if $k_1=k_2$, then $n_1 \neq n_2$ and so $|n_1-n_2| \geq 1$ and we get an improved lower bound of $\delta^2$.   Therefore, the $ \approx \delta^{-2}$ many points considered above are separated by at least $ \gtrsim \delta^3$ and this shows that 
\[
N_{M\delta^3} (\mathcal{O}) \gtrsim \delta^{-2}
\]
for some absolute constant $M>0$.  This is enough to prove that $\lbd F_C \geq 2/3$.
\end{proof}

\subsection{Further remarks on Assumption \ref{ass1}}
	
	We briefly comment on  Assumption \ref{ass1}.  As mentioned above, it is  especially natural if $\alpha=1$ and $\mathbf{I}$ lives in the first level holes of the construction of $F_\emptyset$.  In this case the intervals $S_{\mathbf{i}}\left( \mathbf{I}\right) $ are disjoint subintervals of the unit interval, and  the sum 
	$\sum_{n=1}^{\infty}\sum_{\mathbf{i}\in \mathcal{I}^{n}} |S_{\mathbf{i}}\left( \mathbf{I}\right)| <1.$ But we cannot replace the interval $\mathbf{I}$ by the whole unit interval. The reason why we do not assume that for all $\mathbf{i}=(i_{1},i_{2},\cdots,i_{n})\in \mathcal{I}^{n}$, 
	$$\sup_{n}\sup_{\mathbf{i}\in \mathcal{I}^{n}}\sum_{k=1}^{n}|S_{i_{k+1}\cdots i_{n}}\left( [0,1]\right) |^{\alpha}<\infty$$
	is as follows.  Without loss of generality,  assume that $S_{1}$ is the unique parabolic element and 0 is its fixed point such that $S'_{1}(0)=1$. Since $S'_{1}(x)$ does not vanish in $[0,1]$, we know $1>S'_{1}(x)>0$ for all $x\in (0,1]$. By the Mean Value Theorem,
	$$|S_{1}([0,1])|=S'_{1}(x)(1-0)=S'_{1}(x)$$
	for some point $x\in(0,1)$. As $S_{1}$ is $C^{1+\alpha}$, there exists a constant $c>0$ such that
	$$S'_{1}(0)-S'_{1}(x)\leqslant cx^{\alpha},$$
	thus $S'_{1}(x)\geqslant 1-cx^{\alpha}.$ Therefore, $|S_{1}\left( [0,1]\right) |\geqslant 1-cx^{\alpha}$. Set $\mathbf{i}_{n} := \underbrace{1\,1\cdots 1}_{n}$ to be the word consisting of $n$ copies of the letter $1$, there is a sequence $\left\lbrace x_{n}\right\rbrace $ with $\lim_{n\rightarrow\infty}x_{n}=0$ such that $|S_{\mathbf{i}_{n}}\left( [0,1]\right) |=S’_{1}(x_{n})|S_{\mathbf{i}_{n-1}}\left( [0,1]\right) | $ and $0<x_{n}<|S_{\mathbf{i}_{n-1}}\left( [0,1]\right) | .$Thus $S’_{1}(x_{n})>1-cx_{n}^{\alpha}>1-c|S_{\mathbf{i}_{n-1}}\left( [0,1]\right) | ^{\alpha},$ then $|S_{\mathbf{i}_{n}}\left( [0,1]\right) |>|S_{\mathbf{i}_{n-1}}\left( [0,1]\right) | (1-c|S_{\mathbf{i}_{n-1}}\left( [0,1]\right) | ^{\alpha}).$ Denote $a_{n}=|S_{\mathbf{i}_{n}}\left( [0,1]\right) |^{-\alpha}$.  Since $\lim_{n\rightarrow\infty}|S_{\mathbf{i}_{n}}\left( [0,1]\right) |=0$,  we know for sufficiently large $ n$ we have $$\frac{c}{a_{n-1}}\leqslant\frac{1}{2}.$$  Since $(1-x)^{-\alpha}-1=\alpha x (1-\theta)^{-\alpha-1}, 0<\theta<x$, we know for sufficiently large $ n$, $a_{n}<a_{n-1}(1+\alpha \frac{c}{a_{n-1}}2^{\alpha+1})$. Therefore, for sufficiently large $ n$, there is an integer $N$
	$$|S_{\mathbf{i}_{n}}\left( [0,1]\right) |^{\alpha}>\frac{1}{a_{N}+(n-N)\alpha c2^{\alpha+1}}.$$
	Thus, 
	$$\sup_{n}\sum_{k=1}^{n}|S_{\mathbf{i}_{k}}\left( [0,1]\right) |^{\alpha}\geqslant \sup_{n}\sum_{k=N}^{n}\frac{1}{a_{N}+(n-k)\alpha c2^{\alpha+1}}=\infty.$$

	\subsection{Preliminary estimates}

In this section we establish some preliminary estimates which will be needed in the proof of Theorem \ref{thm 2.7}. We also set up some notation and in Lemma \ref{lem 2.6} we establish a critical exponent type formula for the dimension which may be of interest in its own right.

	Write  $ \mathcal{I}^{*} $ for the set of all finite words with digits in $ \mathcal{I} $ and let $ \mathcal{I}^{n} $ be the space of all words with length $n$ over $ \mathcal{I} $. For $ \mathbf{i}=(i_{1},i_{2},\dots,i_{k})\in \mathcal{I}^{*}$, write $ S_{\mathbf{i}}=S_{i_{1}} \circ S_{i_{2}}\circ\cdots\circ S_{i_{k}}$. 	To compare the derivatives at two points, we use the following \textit{tempered distortion property}. 
	\begin{lemma}\label{lem 2.1}\cite[Lemma 2.2]{ref1}
		Given a parabolic IFS generated by $\left\lbrace S_{i}\right\rbrace_{i\in\mathcal{I}}$ acting on the unit interval. There exists a sequence $ p_{n}\to 0 $ such that, for all $ x,y\in[0,1] $ and $ \mathbf{i}\in \mathcal{I}^{n} $,
		$$\dfrac{|S'_{\mathbf{i}}(x)|}{|S'_{\mathbf{i}}(y)|}\leq e^{np_{n}}.$$
		Moreover, without loss of generality we can assume that $e^{np_{n}}  $ is increasing with $ n $. 
	\end{lemma}

The next lemma allows us to obtain genuine bounded distortion when restricted to the interval $\mathbf{I}$. This crucially uses Assumption \ref{ass1}.

	\begin{lemma}\label{lem 2.2}
		If Assumption \ref{ass1} holds,
		then for all $\mathbf{i}\in\mathcal{I}^{*}$ and all points $x,y\in \mathbf{I}$, 
		$$|S'_{\mathbf{i}}(x)|\approx|S'_{\mathbf{i}}(y)|.$$
		
	\end{lemma}
	\begin{proof}
		Let $$c_{\text{min}}=\min_{i\in\mathcal{I}}\left\lbrace \inf_{x\in [0,1]}|S'_{i}(x)|\right\rbrace .$$
		By (2) of the definition of  parabolic Cantor sets, we know $c_{\text{min}}$ is positive. 
		Since each $S_{i}$ is $C^{1+\alpha}$ and the IFS has only finitely many maps, there exists a number $c$ such that for all $i\in\mathcal{I}$ and $x,y\in \mathbf{I},|S'_{i}(x)-S'_{i}(y)|\leq c|x-y|^{\alpha}$.
		For all $\mathbf{i}=(i_{1},i_{2},\cdots,i_{n})\in \mathcal{I}^{n}$ , applying the chain rule $n$ times, 
		\begin{align*}
			|\log\left( \frac{|S'_{\mathbf{i}}(x)|}{|S'_{\mathbf{i}}(y) |}\right) |
			&\leqslant\sum_{k=1}^{n}|\log\left( \frac{|S'_{i_{k}}\left( S_{i_{k+1}\cdots i_{n}}(x)\right) |}{|S'_{i_{k}}\left( S_{i_{k+1}\cdots i_{n}}(y)\right) |}\right) |\\
			&\leqslant\sum_{k=1}^{n}|\log\left( 1+\frac{|S'_{i_{k}}\left( S_{i_{k+1}\cdots i_{n}}(x)\right) -S'_{i_{k}}\left( S_{i_{k+1}\cdots i_{n}}(y)\right) |}{|S'_{i_{k}}\left( S_{i_{k+1}\cdots i_{n}}(y)\right) |}\right) |\\
			&\leq\sum_{k=1}^{n}\frac{|S'_{i_{k}}(S_{i_{k+1}\cdots i_{n}}(x))-S'_{i_{k}}(S_{i_{k+1}\cdots i_{n}}(y))|}{|S'_{i_{k}}(S_{i_{k+1}\cdots i_{n}}(y))|}  \\
			&\leq\frac{c}{c_{\text{min}}}\sum_{k=1}^{n}|S_{i_{k+1}\cdots i_{n}}(x)-S_{i_{k+1}\cdots i_{n}}(y)|^{\alpha}\\
			&\leq\frac{c}{c_{\text{min}}}\sum_{k=1}^{n}|S_{i_{k+1}\cdots i_{n}}\left( \mathbf{I}\right) |^{\alpha}.
		\end{align*}
		Set $$A=\sup_{n}\sup_{\mathbf{i}\in \mathcal{I}^{n}}\sum_{k=1}^{n}|S_{i_{k+1}\cdots i_{n}}\left( \mathbf{I}\right) |^{\alpha},$$
		then $|\log\left( \frac{|S'_{\mathbf{i}}(x)|}{|S'_{\mathbf{i}}(y) |}\right) |\leqslant \frac{Ac}{c_{\text{min}}},$ thus
		$$e^{-\frac{Ac}{c_{\text{min}}}}\leqslant\frac{|S'_{\mathbf{i}}(x)|}{|S'_{\mathbf{i}}(y) |}\leqslant e^{\frac{Ac}{c_{\text{min}}}},$$
		completing the proof.
	\end{proof}

	For convenience, write
	\begin{equation}\label{formula2.1}
		|S'_{\mathbf{i}}\left( \mathbf{I}\right) |=\sup_{x\in \mathbf{I}}|S'_{\mathbf{i}}\left( x\right) |.
	\end{equation} 
	The next lemma allows us to relate the covering number of an image of $C$ to the covering number of $C$ itself.  
	\begin{lemma}\label{lem 2.3}
		Let $ C $ be a non-empty compact subset of $ \mathbf{I}$. For $ \mathbf{i}\in\mathcal{I}^{*},\delta\in(0,1) ,$
		\begin{equation} \label{formula2.2}
			N_{\delta}\left( S_{\mathbf{i}}\left( C\right) \right) \lesssim N_{\frac{\delta}{|S'_{\mathbf{i}}\left( \mathbf{I}\right) |}}\left( C\right) .
		\end{equation}
	\end{lemma}
	\begin{proof}
		Let $ \left\lbrace U_{\kappa}\right\rbrace  $ be a $ \frac{\delta}{|S'_{\mathbf{i}}\left( \mathbf{I}\right) |}$-cover of $ C $.
		For any $ x,y\in U_{\kappa} $, we have 
		\begin{align*}
			|S_{\mathbf{i}}(x)-S_{\mathbf{i}}(y)|
			&\leq|S'_{\mathbf{i}}\left( \mathbf{I}\right) |\cdot|x-y|\qquad(\text{by the Mean Value Theorem and }(\ref{formula2.1}))\\
			&\leq|S'_{\mathbf{i}}\left( \mathbf{I}\right) |\cdot\frac{\delta}{|S'_{\mathbf{i}}\left( \mathbf{I}\right) |}\\
			&=\delta,
		\end{align*}
		which implies $  \left\lbrace S_{\mathbf{i}}\left( U_{\kappa}\right) \right\rbrace  $ is a $ \delta$-cover of $S_{\mathbf{i}}\left( C\right) .  $ Then 
		$$N_{\delta}\left( S_{\mathbf{i}}\left( C\right) \right) \lesssim N_{\frac{\delta}{|S'_{\mathbf{i}}\left( \mathbf{I}\right) |}}\left( C\right) ,$$
		as required.
	\end{proof}
	
	The next lemma allows us to get good covering estimates for large images of $C$.
	
	\begin{lemma}
		Let $ C $ be a non-empty subset of $ \mathbf{I}$. For $ \mathbf{i}\in\mathcal{I}^{*},\delta\in(0,1) ,$ if $S_{\mathbf{i}}\left( C\right) \nsubseteq \left( F_{\emptyset}\right) _{\delta}$, then 
		\begin{equation} \label{formula2.3}
			\dfrac{\delta}{|S'_{\mathbf{i}}\left( \mathbf{I}\right) |}\leqslant1.
		\end{equation}
	\end{lemma}
	\begin{proof}
		Since $S_{\mathbf{i}}\left( C\right) \nsubseteq \left( F_{\emptyset}\right) _{\delta}$, we can find two points $ x,y$ such that $x\in C$ and $y\in F_{\emptyset}\cap  \mathbf{I} $ satisfying $\delta\leqslant |S_{\mathbf{i}}(x)-S_{\mathbf{i}}(y)|$. By the Mean Value Theorem and (\ref{formula2.1}), there is some point $z\in \mathbf{I}$ such that 
		$$\delta \leq |S_{\mathbf{i}}(x)-S_{\mathbf{i}}(y)|=|S'_{\mathbf{i}}(z)||x-y|\leq|S'_{\mathbf{i}}\left( \mathbf{I}\right) |,$$
		proving the claim.
	\end{proof}
	
	Next we prove an estimate which controls the number of images of $C$ of a given size.
	
	\begin{lemma}
		For all $n\in\mathbb{N},$
		\begin{equation}\label{formula2.4}
			\#\left\lbrace \mathbf{i}\in\mathcal{I}^{*}: 2^{-n-1}\leqslant  |S_{\mathbf{i}}\left( \mathbf{I}\right)|  <2^{-n}\right\rbrace \lesssim N_{2^{-n}}\left( F_{\emptyset}\right) .
		\end{equation}
	\end{lemma}
	\begin{proof}
		Take a $2^{-n}$-cover of $F_{\emptyset}$, denoted by $\left\lbrace B_{\eta}\right\rbrace $. 
		Assume that there are $M$ many elements in $\left\lbrace \mathbf{i}\in\mathcal{I}^{*}:2^{-n-1}\leq  |S_{\mathbf{i}}\left( \mathbf{I}\right)|  <2^{-n}\right\rbrace$ such that the intervals $|S_{\mathbf{i}}\left( \mathbf{I}\right)|$ intersect $B_{\eta}$. Since each interval has length at least $2^{-n-1}$ and their interiors  are pairwise disjoint by the basic assumptions on $\mathbf{I}$, it is clear that $M\leq4$.
		Therefore
		$$	\#\left\lbrace \mathbf{i}\in\mathcal{I}^{*}:2^{-n-1}\leq   |S_{\mathbf{i}}\left( \mathbf{I}\right)|  <2^{-n}\right\rbrace \leqslant 4 N_{2^{-n}}\left( F_{\emptyset}\right)\lesssim N_{2^{-n}}\left( F_{\emptyset}\right),$$
		as required.
	\end{proof}
	
	Finally, we establish a formula for the dimension of the homogeneous attractor $F_C$ in terms of the critical exponent of a certain zeta function.  This may be of interest in its own right.
	
	\begin{lemma}\label{lem 2.6}
		Define the critical exponent 
		$$h=\inf\left\lbrace s\geqslant0: \sum_{k=1}^{\infty}\sum_{\mathbf{i}\in\mathcal{I}^{k}} |S_{\mathbf{i}}\left( \mathbf{I}\right)| ^{s}<\infty\right\rbrace. $$
		Then $h=\dim_{\mathrm{B}}F_{\emptyset}.$
			\end{lemma}
	\begin{proof}
		Let $s>t>\overline{\dim}_{\mathrm{B}}F_{\emptyset},$
		\begin{align*}
			\sum_{k=1}^{\infty}\sum_{\mathbf{i}\in\mathcal{I}^{k}} |S_{\mathbf{i}}\left( \mathbf{I}\right)| ^{s}
			&=\sum_{n=1}^{\infty}\sum_{k=1}^{\infty}\sum_{\substack{\mathbf{i}\in\mathcal{I}^{k} \\ 2^{-n-1}\leqslant  |S_{\mathbf{i}}\left( \mathbf{I}\right)| <2^{-n}} } |S_{\mathbf{i}}\left( \mathbf{I}\right)| ^{s}\\
			&\approx\sum_{n=1}^{\infty}2^{-ns}\sum_{k=1}^{\infty}\sum_{\substack{\mathbf{i}\in\mathcal{I}^{k} \\ 2^{-n-1}\leqslant  |S_{\mathbf{i}}\left( \mathbf{I}\right)| <2^{-n}} }1\\
			&\lesssim\sum_{n=1}^{\infty}2^{-ns}N_{2^{-n}}\left( F_{\emptyset}\right)\qquad(\text{by }(\ref{formula2.4}))\\
			&\lesssim\sum_{n=1}^{\infty}2^{-ns}2^{nt}\qquad (\text{using }t>\overline{\dim}_{\mathrm{B}}F_{\emptyset})\\
			&=\sum_{n=1}^{\infty}2^{-n(s-t)}\\
			&<\infty.
		\end{align*}
		It follows that $h\leqslant \overline{\dim}_{\mathrm{B}}F_{\emptyset}.$
		
		 It remains to prove the reverse inequality. We firstly recall the usual definition of the pressure function of the parabolic Cantor set, which  is defined by
		$$P(s)=\lim_{n\rightarrow\infty}\frac{1}{n} \log \left(\sum_{\mathbf{i}\in \mathcal{I}^{n}}||S'_{\mathbf{i}}||^{s}_{\infty} \right), $$
		see \cite{ref10}. By Lemma \ref{lem 2.1}, we can replace $||S'_{\mathbf{i}}||_{\infty}$ by any derivative value $|S_{\mathbf{i}}(x)|$ for all $x\in[0,1]$ without affecting the definition of the pressure. Therefore, we can use the pressure function 
		$$P(s)=\lim_{n\rightarrow\infty}\frac{1}{n}\log \left(\sum_{\mathbf{i}\in \mathcal{I}^{n}} |S_{\mathbf{i}}\left( \mathbf{I}\right)| ^{s} \right)$$
		by the Mean Value Theorem and Lemma \ref{lem 2.1}. In particular, they have the same minimal root, which we denote by  $t_{0}$. By \cite[Lemma 3.3, Remark 6.6]{ref10}, $t_{0}=\dim_{\mathrm{B}}F_{\emptyset},$ and the box dimension exists. By the root test, it is clear that  $t_0 \leq h$ and this completes the proof.
	\end{proof}

	\subsection{Proof of Theorem \ref{thm 2.7}}
	\begin{proof}
		Since $ F_{C}=\overline{\mathcal{O}} $ and the upper box dimension is stable under taking closures, we just need to estimate $\overline{\dim}_{\mathrm{B}}\mathcal{O} .$   First, since 
		$$ \mathcal{O}=C\cup \left( \bigcup_{n=1}^{\infty}\bigcup_{\mathbf{i}\in \mathcal{I}^{n}}S_{\mathbf{i}}\left( C\right)  \right) \text{ and } F_{\emptyset}\subseteq\overline{\mathcal{O}} ,$$
		we have
		$$\overline{\dim}_{\mathrm{B}}\mathcal{O}\geq\overline{\dim}_{\mathrm{B}}C\text{ and } \overline{\dim}_{\mathrm{B}}\mathcal{O}\geq\dim_{\mathrm{B}}F_{\emptyset}.$$
		Therefore, $ \overline{\dim}_{\mathrm{B}}\mathcal{O}\geq\max\left\lbrace\overline{\dim}_{\mathrm{B}}C, \dim_{\mathrm{B}}F_{\emptyset}\right\rbrace  ,$
		and it remains to prove the reverse inequality.
		
		 Let $ s> \max\left\lbrace\overline{\dim}_{\mathrm{B}}C, \dim_{\mathrm{B}}F_{\emptyset}\right\rbrace,$ and fix $ \delta \in (0,1) .$
		Then
		\begin{align*}
			N_{\delta}\left( \mathcal{O}\right) 
			&= N_{\delta}\left( C\cup \left( \bigcup_{n=1}^{\infty}\bigcup_{\mathbf{i}\in \mathcal{I}^{n}}S_{\mathbf{i}}\left( C\right)  \right)\right)\\
			&=N_{\delta}\left( C\cup  \bigcup_{\substack{\mathbf{i}\in \mathcal{I}^{*}\\S_{\mathbf{i}}\left( C\right) \subset \left( F_{\emptyset}\right) _{\delta} }}S_{\mathbf{i}}\left( C\right)  \cup\bigcup_{\substack{\mathbf{i}\in \mathcal{I}^{*}\\S_{\mathbf{i}}\left( C\right) \nsubseteq \left( F_{\emptyset}\right) _{\delta} }}S_{\mathbf{i}}\left( C\right) \right)\\
			&\leqslant N_{\delta }\left( C\right) +N_{\delta }\left( \bigcup_{\substack{\mathbf{i}\in \mathcal{I}^{*}\\S_{\mathbf{i}}\left( C\right) \subset (F_{\emptyset})_{\delta} }}S_{\mathbf{i}}\left( C\right)  \right) +\sum_{\substack{\mathbf{i}\in \mathcal{I}^{*}\\S_{\mathbf{i}}\left( C\right) \nsubseteq (F_{\emptyset})_{\delta} }}N_{\delta }\left( S_{\mathbf{i}}\left( C\right) \right) \\
			&\lesssim\delta^{-s}+N_{\delta }\left( \bigcup_{\substack{\mathbf{i}\in \mathcal{I}^{*}\\S_{\mathbf{i}}\left( C\right) \subset \left( F_{\emptyset}\right) _{\delta} }}S_{\mathbf{i}}\left( C\right)  \right) +\sum_{\substack{\mathbf{i}\in \mathcal{I}^{*}\\S_{\mathbf{i}}\left( C\right) \nsubseteq \left( F_{\emptyset}\right) _{\delta} }}N_{\delta }\left( S_{\mathbf{i}}(C)\right) .\qquad(\text{since } s>\overline{\dim}_{\mathrm{B}}C)
		\end{align*}
		As 
		$$\bigcup_{\substack{\mathbf{i}\in \mathcal{I}^{*}\\S_{\mathbf{i}}(C)\subset (F_{\emptyset})_{\delta} }}S_{\mathbf{i}}(C) \subset (F_{\emptyset})_{\delta},$$
		we know
		$$N_{\delta }\left( \bigcup_{\substack{\mathbf{i}\in \mathcal{I}^{*}\\S_{\mathbf{i}}(C)\subset (F_{\emptyset})_{\delta} }}S_{\mathbf{i}}(C) \right) \lesssim \delta^{-s}$$
		since $s>\dim_{\mathrm{B}}F_{\emptyset}.$ 
		
		By Lemma \ref{lem 2.2}, for all $x,y\in \mathbf{I}$ and $\mathbf{i}\in\mathcal{I}^{*}$, we have $|S'_{\mathbf{i}}(x)|\approx|S'_{\mathbf{i}}(y)|$. Furthermore, by the Mean Value Theorem, there exists a point $x_{\mathbf{i}}\in \mathbf{I}$ such that 
		$$ |S_{\mathbf{i}}\left( \mathbf{I}\right)| =|S'_{\mathbf{i}}(x_{\mathbf{i}})|\cdot| \mathbf{I}|.$$ 
		Thus
		\begin{equation}\label{formula2.5}
			|S'_{\mathbf{i}}\left( \mathbf{I}\right) |\approx  |S_{\mathbf{i}}\left( \mathbf{I}\right)| .
		\end{equation}
		Therefore, for the second term
		\begin{align*}
			\sum_{\substack{\mathbf{i}\in \mathcal{I}^{*}\\S_{\mathbf{i}}(C)\nsubseteq (F_{\emptyset})_{\delta} }}N_{\delta }(S_{\mathbf{i}}(C))
			&\lesssim\sum_{\substack{\mathbf{i}\in \mathcal{I}^{*}\\S_{\mathbf{i}}(C)\nsubseteq (F_{\emptyset})_{\delta} }}N_{\frac{\delta}{|S'_{\mathbf{i}}\left( \mathbf{I}\right) |}}(C)\qquad(\text{using }(\ref{formula2.2}))\\
			&\lesssim\sum_{\substack{\mathbf{i}\in \mathcal{I}^{*}\\S_{\mathbf{i}}(C)\nsubseteq (F_{\emptyset})_{\delta} }}\left(\frac{\delta}{|S'_{\mathbf{i}}\left( \mathbf{I}\right) |} \right)^{-s} \qquad(\text{by } s>\overline{\dim}_{\mathrm{B}}C\text{ and }(\ref{formula2.3}))\\
			&=\delta^{-s}\sum_{\substack{\mathbf{i}\in \mathcal{I}^{*}\\S_{\mathbf{i}}(C)\nsubseteq (F_{\emptyset})_{\delta} }} |S'_{\mathbf{i}}\left( \mathbf{I}\right) |^{s} \\
			&\approx\delta^{-s}\sum_{\substack{\mathbf{i}\in \mathcal{I}^{*}\\S_{\mathbf{i}}(C)\nsubseteq (F_{\emptyset})_{\delta} }}  |S_{\mathbf{i}}\left( \mathbf{I}\right)| ^{s}\qquad(\text{by }(\ref{formula2.5}))\\
			&\leqslant\delta^{-s}\sum_{k=1}^{\infty}\sum_{\mathbf{i}\in\mathcal{I}^{k}} |S_{\mathbf{i}}\left( \mathbf{I}\right)| ^{s}\\
			&\lesssim\delta^{-s}.\qquad(\text{using Lemma }\ref{lem 2.6} \text{ and }s>\dim_{\mathrm{B}}F_{\emptyset})
		\end{align*}
		Consequently,
		$$N_{\delta}\left( \mathcal{O}\right)\lesssim\delta^{-s}$$
		and this implies
		$$ \overline{\dim}_{\mathrm{B}}\mathcal{O}\leq\max\left\lbrace\overline{\dim}_{\mathrm{B}}C, \dim_{\mathrm{B}}F_{\emptyset}\right\rbrace  ,$$
		completing the proof.
	\end{proof}

	\section{Hyperbolic carpets}

In this section we work in the Euclidean plane and move beyond the self-conformal setting by considering inhomogeneous hyperbolic carpets.  This construction may be thought of as a nonlinear generalisation of self-affine carpets, and our work is therefore best thought of as a nonlinear generalisation of the inhomogeneous self-affine carpets considered in \cite{ref19}. The nonlinearity causes several difficulties, which is partly seen by the fact that our dimension formulae are necessarily in terms of inhomogeneous pressure functions, and not explicit closed form expressions such as those in   \cite{ref19}. 

	\subsection{Hyperbolic carpets: definitions, assumptions, and pressure functions}

		In this section we will introduce  hyperbolic carpets. We also define the pressure functions which we need to state our main results. The attractor of a hyperbolic IFS $\left\lbrace S_{i}\right\rbrace_{i\in\mathcal{I}}  $ acting on the unit square $ [0,1]^{2}$ where the maps are given by $ S_{i}(x,y)=(f_{i}(x),g_{i}(y)) $ is called a \textit{hyperbolic carpet} and the IFS is called a \emph{hyperbolic carpet IFS} if the IFS satisfies the following properties:\\
		
	\noindent (1) there exist positive constants $ \alpha \text{ and } \beta $ such that for all $ i\in\mathcal{I}, f_{i} $ are $ C^{1+\alpha} $ contractions on the unit interval and $g_{i} $ are $ C^{1+\beta} $ contractions on the unit interval.\\
	(2) for all $ i\in\mathcal{I}, f'_{i}(x)\neq0,g'_{i}(y)\neq0   $ for all $ x\in[0,1],y\in[0,1]  $.\\
	(3) for all $ i,j\in\mathcal{I}$,  if $f_{i}((0,1)) \cap f_{j}((0,1))\neq\emptyset$ then $ f_{i}\equiv f_{j} $ and if $g_{i}((0,1)) \cap g_{j}((0,1))\neq\emptyset$, then $ g_{i}\equiv g_{j} .$\\

See Figure \ref{fig:1} for three examples of hyperbolic carpets.

	It is useful to note that  the co-ordinate projections of hyperbolic carpets   are hyperbolic Cantor sets (self-conformal sets) satisfying the open set condition.	Let $ \pi_{1} $ and $ \pi_{2} $ be the projections from the plane to the first and second coordinates respectively and denote
	$$s_{1}(F_{\emptyset})=\dim_{\mathrm{B}}\pi_{1}(F_{\emptyset}),~~~s_{2}(F_{\emptyset})=\dim_{\mathrm{B}}\pi_{2}(F_{\emptyset}).$$
	These values $ s_{1}(F_{\emptyset}) $ and $ s_{2}(F_{\emptyset}) $ exist because the projections are hyperbolic Cantor sets (see \cite[Corollary 4.6]{ref4}). Given an arbitrary compact set $C \subseteq [0,1]^2$, let
	$$\underline{s}_{1}(C)=\underline{\dim}_{\mathrm{B}}\pi_{1}(C),~~~\underline{s}_{2}(C)=\underline{\dim}_{\mathrm{B}}\pi_{2}(C),$$
	$$\overline{s}_{1}(C)=\overline{\dim}_{\mathrm{B}}\pi_{1}(C),~~~\overline{s}_{2}(C)=\overline{\dim}_{\mathrm{B}}\pi_{2}(C).$$
	Since we make no assumptions on $ C $, these box dimensions may not exist, and so we use the upper and lower box dimensions. 	For all $\mathbf{i}\in\mathcal{I}^{*},$ write
	$$c(\mathbf{i})=\min\left\lbrace ||f'_{\mathbf{i}}||_{\infty},||g'_{\mathbf{i}}||_{\infty}\right\rbrace \text{~~~and ~~}d(\mathbf{i})=\max\left\lbrace ||f'_{\mathbf{i}}||_{\infty},||g'_{\mathbf{i}}||_{\infty}\right\rbrace$$
	 and  
	$$
	\begin{aligned}
		\pi_\mathbf{i} &=
		\begin{cases}
			\pi_1, & \text{if } d(\mathbf{i}) \text{ is in the x-coordinate} \\
			\pi_2, & \text{if } d(\mathbf{i}) \text{ is in the y-coordinate}
		\end{cases} \\[6pt]
		s_\mathbf{i}(F_\emptyset) &=
		\begin{cases}
			s_1(F_\emptyset), & \text{if } d(\mathbf{i}) \text{ is in the x-coordinate} \\
			s_2(F_\emptyset), & \text{if } d(\mathbf{i}) \text{ is in the y-coordinate}
		\end{cases} \\[6pt]
		\underline{s}_\mathbf{i}(C) &=
		\begin{cases}
			\underline{s}_1(C), & \text{if } d(\mathbf{i}) \text{ is in the x-coordinate} \\
			\underline{s}_2(C), & \text{if } d(\mathbf{i}) \text{ is in the y-coordinate.}
		\end{cases}\\[6pt]
		\overline{s}_\mathbf{i}(C) &=
		\begin{cases}
			\overline{s}_1(C), & \text{if }d(\mathbf{i}) \text{ is in the x-coordinate} \\
			\overline{s}_2(C), & \text{if } d(\mathbf{i}) \text{ is in the y-coordinate.}
		\end{cases}
	\end{aligned}
	$$
	
	In the above definitions if $c(\mathbf{i}) = d(\mathbf{i})$, then we can choose $\pi_1$ or $\pi_2$ arbitrarily, and also with the other definitions.   In 2019, Burrell proved that given a hyperbolic IFS acting on the unit interval and for any non-empty compact subset of $[0,1]$, the expected formula holds, see \cite[Corollary 2]{ref7}. Therefore, 
	\begin{equation} \label{formula3.1}
		\overline{\dim}_{\mathrm{B}}\pi_{1}(\mathcal{O})=\max\left\lbrace\overline{s}_{1}(C), s_{1}(F_{\emptyset}) \right\rbrace \quad \text{ and } \quad \overline{\dim}_{\mathrm{B}}\pi_{2}(\mathcal{O})=\max\left\lbrace\overline{s}_{2}(C), s_{2}(F_{\emptyset}) \right\rbrace.
	\end{equation}
	It is clear that
	$$\max\left\lbrace\underline{s}_{1}(C), s_{1}(F_{\emptyset})\right\rbrace\leq \underline{\dim}_{\mathrm{B}}\pi_{1}(\mathcal{O})\quad \text{ and } \quad \max\left\lbrace\underline{s}_{2}(C), s_{2}(F_{\emptyset})\right\rbrace\leq \underline{\dim}_{\mathrm{B}}\pi_{2}(\mathcal{O}).$$
	It follows that for any  sufficiently small $ \varepsilon ,\text{ any }\mathbf{i}\in\mathcal{I}^*$ and all $ \delta\in(0,1) ,$ we have
	\begin{equation} \label{formula3.2}
		N_{\delta}(\pi_{\mathbf{i}}(\mathcal{O}))\gtrsim\delta^{-\max\left\lbrace \underline{s}_{\mathbf{i}}(C), s_{\mathbf{i}}(F_{\emptyset})\right\rbrace+\varepsilon}.
	\end{equation}
	For convenience, we write 
	$$\underline{\gamma}_{1}=\max\left\lbrace s_{1}(F_{\emptyset}),\underline{s}_{1}(C)\right\rbrace,~~~\overline{\gamma}_{1}=\max\left\lbrace s_{1}(F_{\emptyset}),\overline{s}_{1}(C)\right\rbrace,$$
	$$\underline{\gamma}_{2}=\max\left\lbrace s_{2}(F_{\emptyset}),\underline{s}_{2}(C)\right\rbrace,~~~\overline{\gamma}_{2}=\max\left\lbrace s_{2}(F_{\emptyset}),\overline{s}_{2}(C)\right\rbrace.$$
	We will now work towards defining the inhomogeneous pressure functions. For all $\mathbf{i}\in \mathcal{I}^{*}  ,$ write
	$$||f'_{\mathbf{i}}||^{\underline{\gamma}_{1} }_{\infty}||g'_{\mathbf{i}}||^{s-\underline{\gamma}_{1} }_{\infty}=\underline{\Phi}^{s}_{1}(\mathbf{i}),~~~||f'_{\mathbf{i}}||^{\overline{\gamma}_{1} }_{\infty}||g'_{\mathbf{i}}||^{s-\overline{\gamma}_{1} }_{\infty}=\overline{\Phi}^{s}_{1}(\mathbf{i}),$$
	$$||g'_{\mathbf{i}}||^{\underline{\gamma}_{2} }_{\infty}||f'_{\mathbf{i}}||^{s-\underline{\gamma}_{2} }_{\infty}=\underline{\Phi}^{s}_{2}(\mathbf{i}),~~~||g'_{\mathbf{i}}||^{\overline{\gamma}_{2} }_{\infty}||f'_{\mathbf{i}}||^{s-\overline{\gamma}_{2} }_{\infty}=\overline{\Phi}^{s}_{2}(\mathbf{i}).$$
	By the chain rule, for all $ \mathbf{i}_{1}\in \mathcal{I}^{n_{1}}, \mathbf{i}_{2}\in \mathcal{I}^{n_{2}}$, we know 	$$||f'_{\mathbf{i}_{1}\mathbf{i}_{2}}||_{\infty}=|f'_{\mathbf{i}_{1}} \left( f_{\mathbf{i}_{2}}(x_{0})\right) |\cdot|f'_{\mathbf{i}_{2}}(x_{0})| $$ 
	for some $ x_{0}\in[0,1] $. Thus, by the bounded distortion property, see\cite[Proposition 4.1]{ref4},
	\begin{equation}\label{formula3.3}
		||f'_{\mathbf{i}_{1}\mathbf{i}_{2}}||_{\infty}\approx ||f'_{\mathbf{i}_{1}}||_{\infty}\cdot ||f'_{\mathbf{i}_{2}}||_{\infty}.
	\end{equation}
	Similarly,
	\begin{equation}\label{formula3.4}
		||g'_{\mathbf{i}_{1}\mathbf{i}_{2}}||_{\infty}\approx ||g'_{\mathbf{i}_{1}}||_{\infty}\cdot ||g'_{\mathbf{i}_{2}}||_{\infty} .
	\end{equation}
	Therefore, by (\ref{formula3.3}) and (\ref{formula3.4}),
	for all $ \mathbf{i}_{1}\in \mathcal{I}^{n_{1}}, \mathbf{i}_{2}\in \mathcal{I}^{n_{2}},$ we have
	\begin{equation}\label{formula3.5}
		\underline{\Phi}^{s}_{j}(\mathbf{i}_{1}\mathbf{i}_{2})\approx\underline{\Phi}^{s}_{j}(\mathbf{i}_{1})\underline{\Phi}^{s}_{j}(\mathbf{i}_{2})\text{~~~and~~~}\overline{\Phi}^{s}_{j}(\mathbf{i}_{1}\mathbf{i}_{2})\approx\overline{\Phi}^{s}_{j}(\mathbf{i}_{1})\overline{\Phi}^{s}_{j}(\mathbf{i}_{2}), ~~j=1,2.
	\end{equation}

For all $s\in\mathbb{R}$, define the pressure functions as follows
$$\underline{P}_{1}(s)=\lim_{n\rightarrow\infty}\left( \sum_{\mathbf{i}\in \mathcal{I}^{n}}\underline{\Phi}^{s}_{1}(\mathbf{i})\right) ^{\frac{1}{n}},~~~\overline{P}_{1}(s)=\lim_{n\rightarrow\infty}\left( \sum_{\mathbf{i}\in \mathcal{I}^{n}}\overline{\Phi}^{s}_{1}(\mathbf{i})\right) ^{\frac{1}{n}},$$
$$\underline{P}_{2}(s)=\lim_{n\rightarrow\infty}\left( \sum_{\mathbf{i}\in \mathcal{I}^{n}}\underline{\Phi}^{s}_{2}(\mathbf{i})\right) ^{\frac{1}{n}},~~~\overline{P}_{2}(s)=\lim_{n\rightarrow\infty}\left( \sum_{\mathbf{i}\in \mathcal{I}^{n}}\overline{\Phi}^{s}_{2}(\mathbf{i})\right) ^{\frac{1}{n}}.$$

It is straightforward, but important, to note that the limits above exist. 

\begin{lemma}
	For all $s\in\mathbb{R},$ the pressure functions $\underline{P}_{1}(s),\overline{P}_{1}(s),\underline{P}_{2}(s)\text{ and }  \overline{P}_{2}(s)$ exist.
\end{lemma}
\begin{proof}
	We will prove $ \overline{P}_{1}(s) $ exists. The proofs of $\underline{P}_{1}(s),\underline{P}_{2}(s)\text{ and }  \overline{P}_{2}(s)$ are similar and omitted.
	By (\ref{formula3.5}), we know
	$$\sum_{\mathbf{i}\in \mathcal{I}^{n+m}}\overline{\Phi}^{s}_{1}(\mathbf{i})\approx\left( \sum_{\mathbf{i}\in \mathcal{I}^{n}}\overline{\Phi}^{s}_{1}(\mathbf{i})\right) \left( \sum_{\mathbf{i}\in \mathcal{I}^{m}}\overline{\Phi}^{s}_{1}(\mathbf{i})\right) .$$
	Denote $b_{n}=\log\left( \sum_{\mathbf{i}\in \mathcal{I}^{n}}\overline{\Phi}^{s}_{1}(\mathbf{i})\right) $. 
	Then there exists a constant $D$ such that $b_{n+m}\leq b_{n}+b_{m}+D.$ It is clear that $b_{n+m}+D\leq \left( b_{n}+D\right) +\left( b_{m}+D\right) .$
	By the Fekete Lemma, see\cite[Proposition 1.1]{ref4}, $\lim_{n\rightarrow\infty}\frac{b_{n}+D}{n}$ exists. It follows that $\lim_{n\rightarrow\infty}\frac{b_{n}}{n}$ exists. Thus $ \overline{P}_{1}(s) $ exists.
\end{proof}
It is clear that the pressure functions are continuous. We also claim that the pressure functions are strictly decreasing. We just briefly write a proof of $\overline{P}_{1}(s).$ By the definition of the contraction map, $ ||g'_{\mathbf{i}}||_{\infty}\leq\rho^{n} $  for all $\mathbf{i}\in \mathcal{I}^{n}  $ and some $ \rho\in (0,1).$ It follows that for any positive number $\varepsilon,$
$$\sum_{\mathbf{i}\in\mathcal{I}^{n}}\overline{\Phi}^{s+\varepsilon}_{1}(\mathbf{i})\leq\rho^{n\varepsilon}\sum_{\mathbf{i}\in\mathcal{I}^{n}}\overline{\Phi}^{s}_{1}(\mathbf{i}).$$
Therefore, $ \overline{P}_{1}(s+\varepsilon)\leq \rho^{\varepsilon}\overline{P}_{1}(s)<\overline{P}_{1}(s).$

The next lemma shows that the pressure decreases to at most 1 at a natural threshold.  This ensures the existence of a unique root of the log of the pressure and  ensures that our later estimates are non-trivial, that is, they beat simple product style estimates.
\begin{lemma}\label{lem 3.2}
	$\underline{P}_{1}(\underline{\gamma}_{1}+\underline{\gamma}_{2})=\underline{P}_{2}(\underline{\gamma}_{1}+\underline{\gamma}_{2})\leq1,\text{ and }\overline{P}_{1}(\overline{\gamma}_{1}+\overline{\gamma}_{2})=\overline{P}_{2}(\overline{\gamma}_{1}+\overline{\gamma}_{2})\leq1 $.
\end{lemma}
	Before giving the proof of Lemma \ref{lem 3.2}, we recall the definition of the pressure function of hyperbolic IFS. Consider a hyperbolic IFS $\left\lbrace h_{i}\right\rbrace_{i\in \mathcal{I}} $ acting on the unit interval which generates a hyperbolic Cantor set   $F'_{\emptyset}$. Then the pressure function is defined by 
	$$p(s)=\lim_{n\rightarrow\infty}\left(\sum_{\mathbf{i}\in\mathcal{I}^{n}} |h_{\mathbf{i}}([0,1])|^{s}\right)^{\frac{1}{n}} .$$
	For similar reasons to those used above, it is clear that $p(s)$ is strictly decreasing and continuous. 
	By the bounded distortion property, we can replace $|h_{\mathbf{i}}([0,1])|$ by any derivative value $|h'(x)|$ for $x\in[0,1]$ without affecting the definition of the pressure function. In particular, pressures defined in this way define a unique  $t'_{0}$ such that $p(t'_0) = 1$. Furthermore, it is well known that 
	\begin{equation}\label{formula3.6}
		t'_{0}=\dim_{\mathrm{H}}F'_{\emptyset}=\dim_{\mathrm{B}}F'_{\emptyset},
	\end{equation}
further details can be found in \cite[Chapter 5]{ref4}. It is also a simple consequence of the root test that $t_0'$ is  the critical exponent of the  corresponding zeta function $\sum_{n=1}^{\infty}\sum_{\mathbf{i}\in\mathcal{I}^{n}} |h_{\mathbf{i}}([0,1])|^{s}$. That is,
$$t'_{0}=\inf\left\lbrace s\geqslant0: \sum_{n=1}^{\infty}\sum_{\mathbf{i}\in\mathcal{I}^{n}} |h_{\mathbf{i}}([0,1])|^{s}< \infty \right\rbrace. $$

\noindent \emph{Proof of Lemma \ref{lem 3.2}.} 	We only prove $\underline{P}_{1}(\underline{\gamma}_{1}+\underline{\gamma}_{2})\leq1$, the other cases are similar and omitted. Let $\mathcal{F}$ and $\mathcal{G}$ be the index sets consisting of all distinct maps of $\left\lbrace f_{i}\right\rbrace $ and $\left\lbrace g_{i}\right\rbrace $ respectively. Denote $\mathcal{F}^{n}=\left\lbrace \mathbf{i}=\left( i_{1},\cdots,i_{n}\right) :i_{k}\in\mathcal{F}, k=1,\cdots,n\right\rbrace $ and $\mathcal{G}^{n}=\left\lbrace \mathbf{i}=\left( i_{1},\cdots,i_{n}\right) :i_{k}\in\mathcal{G}, k=1,\cdots,n\right\rbrace .$
	It is trivial that 
	$$\sum_{\mathbf{i}\in \mathcal{I}^{n}}||f'_{\mathbf{i}}||_{\infty}^{\underline{\gamma}_{1}}||g'_{\mathbf{i}}||_{\infty}^{\underline{\gamma}_{2}}\leq\left( \sum_{\mathbf{i}\in \mathcal{F}^{n}}||f'_{\mathbf{i}}||_{\infty}^{\underline{\gamma}_{1}}\right) \left( \sum_{\mathbf{i}\in \mathcal{G}^{n}}||g'_{\mathbf{i}}||_{\infty}^{\underline{\gamma}_{2}}\right). $$
	By (\ref{formula3.6}) and the monotonicity of the pressure function  of hyperbolic Cantor sets, it is clear that 
	$$\lim_{n\rightarrow\infty}\left( \sum_{\mathbf{i}\in \mathcal{F}^{n}}||f'_{\mathbf{i}}||_{\infty}^{\underline{\gamma}_{1}} \right)^{\frac{1}{n}}\leqslant1~~~ \text{ and }~~~\lim_{n\rightarrow\infty}\left( \sum_{\mathbf{i}\in \mathcal{G}^{n}}||g'_{\mathbf{i}}||_{\infty}^{\underline{\gamma}_{2}} \right)^{\frac{1}{n}}\leqslant1.$$
	Thus 
	\begin{align*}
		\underline{P}_{1}(\underline{\gamma}_{1}+\underline{\gamma}_{2})\leqslant\left( \lim_{n\rightarrow\infty}\left( \sum_{\mathbf{i}\in \mathcal{F}^{n}}||f'_{\mathbf{i}}||_{\infty}^{\underline{\gamma}_{1}} \right)^{\frac{1}{n}}\right) \left( \lim_{n\rightarrow\infty}\left( \sum_{\mathbf{i}\in \mathcal{G}^{n}}||g'_{\mathbf{i}}||_{\infty}^{\underline{\gamma}_{2}} \right)^{\frac{1}{n}}\right) \leq1,
	\end{align*}
	completing the proof. \hfill \qed 
	
Therefore, it is reasonable to denote $ \underline{s}_{1},\overline{s}_{1}, \underline{s}_{2}\text{ and }\overline{s}_{2}$ as the unique roots of the pressure functions $\log \underline{P}_{1}(s),\log \overline{P}_{1}(s), \log \underline{P}_{2}(s)  $ and $\log  \overline{P}_{2}(s) $ respectively, that is,
$$\underline{s}_{1}=\left\lbrace s\in\mathbb{R}:\underline{P}_{1}(s)=1\right\rbrace ,$$
$$\overline{s}_{1}=\left\lbrace s\in\mathbb{R}:\overline{P}_{1}(s)=1\right\rbrace ,$$
$$\underline{s}_{2}=\left\lbrace s\in\mathbb{R}:\underline{P}_{2}(s)=1\right\rbrace ,$$
$$\overline{s}_{2}=\left\lbrace s\in\mathbb{R}:\overline{P}_{2}(s)=1\right\rbrace .$$
By the bounded distortion property, we can replace $ ||f'_{\mathbf{i}}||_{\infty}$ and $ ||g'_{\mathbf{i}}||_{\infty} $ by $|f'_{\mathbf{i}}(x)|  $ and $|g'_{\mathbf{i}}(y)|  $ for any $ (x,y)\in [0,1]^2$ without affecting the definition of the pressure functions. Furthermore, the pressure functions have the same roots as the original pressure functions. Since we need to handle all images of $C$, we need to work with zeta functions instead of pressure functions. The next lemma establishes that the roots of the pressures defined above coincide with the critical exponents of the corresponding zeta functions.  
\begin{lemma}
	Each root of the pressure functions coincides with the critical exponent of the  corresponding zeta functions, that is, $ \underline{s}_{1},\overline{s}_{1}, \underline{s}_{2}\text{ and }\overline{s}_{2}$ are the critical exponents of  $$\sum_{n=1}^{\infty}\sum_{\mathbf{i}\in \mathcal{I}^{n}}	\underline{\Phi}^{s}_{1}(\mathbf{i}),~~\sum_{n=1}^{\infty}\sum_{\mathbf{i}\in \mathcal{I}^{n}}	\overline{\Phi}^{s}_{1}(\mathbf{i}),~~\sum_{n=1}^{\infty}\sum_{\mathbf{i}\in \mathcal{I}^{n}}	\underline{\Phi}^{s}_{2}(\mathbf{i})\text{ and }~~\sum_{n=1}^{\infty}\sum_{\mathbf{i}\in \mathcal{I}^{n}}	\overline{\Phi}^{s}_{2}(\mathbf{i})$$
	respectively.
\end{lemma} 
\begin{proof}
	We just prove $\overline{s}_{1}$ is the critical exponent of $\sum_{n=1}^{\infty}\sum_{\mathbf{i}\in \mathcal{I}^{n}}	\overline{\Phi}^{s}_{1}(\mathbf{i}).$
	Let $s'$ be the critical exponent of $\sum_{n=1}^{\infty}\sum_{\mathbf{i}\in \mathcal{I}^{n}}	\overline{\Phi}^{s}_{1}(\mathbf{i}).$ By the root test, if $s\geqslant s'$, then $\overline{P}_{1}(s)\leq1$ and if $s\leqslant s'$, then $\overline{P}_{1}(s)\geq1$. It follows that $s'$ is a root of $\overline{P}_{1}(s)$. By the uniqueness of the root, we know $\overline{s}_{1}=s'.$
\end{proof}
Similarly, we can replace $ ||f'_{\mathbf{i}}||_{\infty}$ and $ ||g'_{\mathbf{i}}||_{\infty} $ by $|f'_{\mathbf{i}}(x)|  $ and $|g'_{\mathbf{i}}(y)|  $ for any $ (x,y)\in [0,1]^2$ without affecting the definition of the zeta function. Furthermore, the zeta functions have the same critical exponents as the corresponding original zeta functions.

\subsection{Homogeneous pressure  and box dimension of the hyperbolic carpets}
We recall the definition of the pressure function of the hyperbolic carpets. 
\begin{definition}
	For all $s\in\mathbb{R},$ the topological pressure function of the hyperbolic carpet is defined by
	$$P(t)=\lim_{n\rightarrow\infty}\left( \sum_{\mathbf{i}\in \mathcal{I}^{n}}d(\mathbf{i})^{s_{\mathbf{i}}(F_{\emptyset})}c(\mathbf{i})^{t-s_{\mathbf{i}}(F_{\emptyset})}\right) ^{\dfrac{1}{n}}.$$
\end{definition}
By \cite[Lemma 3.6]{ref5}, $P(t)$ is strictly decreasing and there is a unique $s_{0}$ such that $P(s_{0})=1$. Furthermore, by \cite[Corollary 3.10]{ref5}, 
 $s_{0}=\dim_{\mathrm{B}}F_{\emptyset}.$ By the root test, $s_{0}$ is the critical exponent of the zeta function $$\sum_{n=1}^{\infty}\sum_{\mathbf{i}\in \mathcal{I}^{n}}d(\mathbf{i})^{s_{\mathbf{i}}(F_{\emptyset})}c(\mathbf{i})^{t-s_{\mathbf{i}}(F_{\emptyset})}.$$
\begin{lemma}\label{lem 3.4}
	Given a hyperbolic IFS $\left\lbrace S_{i}\right\rbrace_{i\in\mathcal{I}}  $ acting on the unit square $ [0,1]^{2}$ where the maps are given by $ S_{i}(x,y)=(f_{i}(x),g_{i}(y)) $. Suppose that  $ C $ is a non-empty compact subset of the unit square.
	If $s_{j}(F_{\emptyset})\geqslant\overline{s}_{j}(C),j=1,2$, then $s_{0}=\max\left\lbrace \overline{s}_{1},\overline{s}_{2}\right\rbrace .$
\end{lemma}
\begin{proof}
	Since $s_{j}(F_{\emptyset})\geqslant\overline{s}_{j}(C),j=1,2,$ we know $\overline{\gamma}_{1}=s_{1}(F_{\emptyset}) $ and $\overline{\gamma}_{2}=s_{2}(F_{\emptyset}) .$
	It is trivial that 
	$$\max\left\lbrace \overline{\Phi}^{t}_{1}(\mathbf{i}),\overline{\Phi}^{t}_{2}(\mathbf{i})\right\rbrace\leqslant d(\mathbf{i})^{s_{\mathbf{i}}(F_{\emptyset})}c(\mathbf{i})^{t-s_{\mathbf{i}}(F_{\emptyset})}\leqslant\overline{\Phi}^{t}_{1}(\mathbf{i})+\overline{\Phi}^{t}_{2}(\mathbf{i}) .$$
	Then 
	$$\sum_{n=1}^{\infty}\sum_{\mathbf{i}\in \mathcal{I}^{n}}d(\mathbf{i})^{s_{\mathbf{i}}(F_{\emptyset})}c(\mathbf{i})^{t-s_{\mathbf{i}}(F_{\emptyset})}\approx\sum_{n=1}^{\infty}\sum_{\mathbf{i}\in \mathcal{I}^{n}}\overline{\Phi}^{t}_{1}(\mathbf{i})+\sum_{n=1}^{\infty}\sum_{\mathbf{i}\in \mathcal{I}^{n}}\overline{\Phi}^{t}_{2}(\mathbf{i})$$
	and so  $s_{0}=\max\left\lbrace \overline{s}_{1},\overline{s}_{2}\right\rbrace .$
\end{proof}

\subsection{Main results:~inhomogeneous hyperbolic carpets}

In this section we state our main results on inhomogeneous hyperbolic carpets.  This will give upper and lower bounds for  the upper box dimension in terms of the inhomogeneous pressure functions defined in the previous section.  In many cases, the upper and lower bounds will coincide to give a precise formula.   However, we require a technical assumption which we now describe. This assumption involves the Assouad dimension, which is a different notion of fractal dimension.    The Assouad dimension of a bounded set $F \subseteq \mathbb{R}^d$ is defined by 
$$
\begin{aligned}
	\dim_{\mathrm{A}}F
	= \inf \Bigl\{ \gamma:\ 
	&\text{there exists   } D>0 \text{ such that for all }0<r<R,\\
	& \sup_{x\in F}N_{r}(B(x,R)\cap F)\leq D\left( \frac{R}{r}\right)^{\gamma}
	\Bigr\}.
\end{aligned}
$$
This dimension is more sensitive to local behaviour and the following assumption allows us to control the local geometry in a way consistent with the global geometry. We refer the reader to \cite{ref3} for more background on Assouad dimension, but note that $\ubd F \leq \dim_{\mathrm{A}}F$ always holds.
\begin{assumption}\label{ass2}
	$\dim_{\mathrm{A}}\pi_{j}(C) \leq\max\left\lbrace s_{j}(F_{\emptyset}),\overline{s}_{j}(C)\right\rbrace,j=1,2 .$
\end{assumption}
Assumption \ref{ass2} is necessary for our main result.  Indeed, counterexamples already exist in the case when the defining hyperbolic IFS consists of affine maps.  These were described in   \cite[Subsection 3.2]{ref19}.   Moreover, there are many situations where we can easily verify that the assumption is satisfied.  For example, if $C$ projects to an Ahlfors regular set onto the two coordinate axes, then the assumption is satisfied.  

We can now state our main result on inhomogeneous hyperbolic carpets.
\begin{theorem}\label{thm4.1}
	Let  $\left\lbrace S_{i}\right\rbrace_{i\in\mathcal{I}}  $ be a   hyperbolic carpet IFS acting on the unit square $ [0,1]^{2}$  and let  $ C $ be a non-empty compact subset of $[0,1]^2$.
	If Assumption \ref{ass2} holds, then
	$$\max\left\lbrace\underline{\dim}_{\mathrm{B}}C, \underline{s}_{1},\underline{s}_{2}\right\rbrace\leq\underline{\dim}_{\mathrm{B}}F_{C}\leq\overline{\dim}_{\mathrm{B}}F_{C}\leq\max\left\lbrace\overline{\dim}_{\mathrm{B}}C, \overline{s}_{1},\overline{s}_{2}\right\rbrace .$$
\end{theorem}

The following corollary is immediate.
\begin{corollary}
	Let  $\left\lbrace S_{i}\right\rbrace_{i\in\mathcal{I}}  $ be a   hyperbolic carpet IFS acting on the unit square $ [0,1]^{2}$  and let  $ C $ be a non-empty compact subset of $[0,1]^2$.
	If Assumption \ref{ass2} holds and the box dimensions of $C$ and its coordinate projections exist, then the box dimension of $F_C$ exists and
	$$\dim_{\mathrm{B}}F_{C}=\max\left\lbrace\dim_{\mathrm{B}}C, \overline{s}_{1},\overline{s}_{2}\right\rbrace .$$
\end{corollary}
Using  Lemma \ref{lem 3.4}, we   get the following corollary where we can recover the `expected formula'. It is clear from the results above that the expected formula often will not hold in this setting.
\begin{corollary}
	Let  $\left\lbrace S_{i}\right\rbrace_{i\in\mathcal{I}}  $ be a   hyperbolic carpet IFS acting on the unit square $ [0,1]^{2}$  and let  $ C $ be a non-empty compact subset of $[0,1]^2$.
	If Assumption \ref{ass2} holds, and $s_{j}(F_{\emptyset})\geqslant \overline{s}_{j}(C),j=1,2$, then
	$$\overline{\dim}_{\mathrm{B}}F_{C}=\max\left\lbrace \dim_{\mathrm{B}}F_{\emptyset},\overline{\dim}_{\mathrm{B}}C\right\rbrace ,$$
	which means the expected formula holds.
\end{corollary}

If Assumption \ref{ass2} does not hold, then we can still get upper bounds for the upper box dimension of $F_C$ but we need to replace the upper box dimensions of the projections of $C$ with the Assouad dimensions of the projections of $C$ when we define the inhomogeneous pressure functions.  We leave precise formulation of these estimates to the reader. 

\subsection{Preliminary estimates}

Before giving the proof of Theorem \ref{thm4.1}, we establish some preliminary estimates and introduce some further   notation.

For $\mathbf{i}=(i_{1},i_{2},\dots,i_{k})\in \mathcal{I}^{*}$, let $ \overline{\mathbf{i}}=(i_{1},i_{2},\dots,i_{k-1})\in \mathcal{I}^{*}\cup\left\lbrace \omega\right\rbrace $, where $ \omega $ is the empty word.  
For $ \delta\in(0,1] $, define $ \delta$-stopping, $\mathcal{I}_{\delta} $ as follows
$$\mathcal{I}_{\delta}=\left\lbrace \mathbf{i}=(i_{1},i_{2},\dots,i_{k})\in \mathcal{I}^{*}: c(\mathbf{i})<\delta\leq c(\overline{\mathbf{i}}) \right\rbrace .$$ 
We claim that if $ \mathbf{i}=(i_{1},i_{2},\dots,i_{k})\in \mathcal{I}_{\delta} $, then
\begin{equation}\label{formula3.7}
	c(\mathbf{i})\approx\delta
\end{equation}
and 
\begin{equation}\label{formula3.8}
	\delta \approx c(\mathbf{i})\leq d(\mathbf{i}).
\end{equation}
By the chain rule, we know $||f'_{\mathbf{i}}||_{\infty}=|f'_{\overline{\mathbf{i}}}(f_{i_{k}}(x))|\cdot|f'_{i_{k}}(x)|$ for some $x\in[0,1]$. Denote $c' = \min_{i\in \mathcal{I}}\left\lbrace \min_{x\in[0,1]}|f'_{i}(x)|,\min_{y\in[0,1]}|g'_{i}(y)| \right\rbrace   .$ Since the derivatives $ f'_{i} $ and $g'_{i}  $ do not vanish, we have $c'>0.$ Then by the bounded distortion property and the definition of $c'$, we know $||f'_{\mathbf{i}}||_{\infty}\gtrsim c'||f'_{\overline{\mathbf{i}}}||_{\infty}.$ Similarly  $||g'_{\mathbf{i}}||_{\infty}\gtrsim c'||g'_{\overline{\mathbf{i}}}||_{\infty}.$ Thus we have proved (\ref{formula3.7}) and (\ref{formula3.8}).

The next lemma allows us to estimate the covering number of an image of $C$.  Due to the non-conformality, this cannot be simply expressed in terms of the covering number of $C$.  This is also where we need Assumption \ref{ass2}.

\begin{lemma}\label{lem 4.3}
	Let $ \delta,\varepsilon\in(0,1] $ and $ s> \overline{\dim}_{\mathrm{B}}C$. Suppose that  Assumption \ref{ass2} holds. Let $C$ be a non-empty compact subset of $[0,1]^{2}.$
	For any $ \mathbf{i}\in\mathcal{I}^{*}\cup\left\lbrace\omega \right\rbrace  $ with $ c(\mathbf{i})\geqslant\delta $, we have
	\begin{equation} \label{formula3.9}
		N_{\delta}(S_{\mathbf{i}}(C))\lesssim \delta^{-s-\varepsilon}d(\mathbf{i})^{\max\left\lbrace \overline{s}_{\mathbf{i}}(C),s_{\mathbf{i}}(F_{\emptyset})    \right\rbrace } c(\mathbf{i})^{s-\max\left\lbrace \overline{s}_{\mathbf{i}}(C),s_{\mathbf{i}}(F_{\emptyset})    \right\rbrace}.
	\end{equation}
\end{lemma}
\begin{proof}
	Firstly, let $ \left\lbrace B_{\eta} \right\rbrace  $ be a $ \frac{\delta}{c(\mathbf{i})} -$cover of $ C $. Then $ N_{\frac{\delta}{c(\mathbf{i})}} (C)\lesssim \left( \frac{c(\mathbf{i})}{\delta}\right) ^{s+\varepsilon},$ where the implicit constant depends on  $ \varepsilon $. The balls $ B_{\eta} $ will map to the ellipses with minor axis $ \frac{\delta\beta_{2}(\mathbf{i})}{c(\mathbf{i})}$ and major axis $ \frac{\delta\beta_{1}(\mathbf{i})}{c(\mathbf{i})}$ under $ S_{\mathbf{i}} $, where $\beta_{2}(\mathbf{i})=\min\left\lbrace |f'_{\mathbf{i}}(x_{\mathbf{i}})|,|g'_{\mathbf{i}}(y_{\mathbf{i}})|\right\rbrace   $ and $\beta_{1}(\mathbf{i})=\max\left\lbrace |f'_{\mathbf{i}}(x_{\mathbf{i}})|,|g'_{\mathbf{i}}(y_{\mathbf{i}})|\right\rbrace   $ for some point $ (x_{\mathbf{i}},y_{\mathbf{i}}) \in [0,1]^{2}$. We claim that $ \frac{\delta\beta_{2}(\mathbf{i})}{c(\mathbf{i})}\approx\delta  .$
	If for all points $ (x,y) \in [0,1]^{2}$ such that $|f'_{\mathbf{i}}(x)|<|g'_{\mathbf{i}}(y)|$ or $|g'_{\mathbf{i}}(y)|<|f'_{\mathbf{i}}(x)|$, then by bounded distortion property, $ \frac{\delta\beta_{2}(\mathbf{i})}{c(\mathbf{i})}\approx\delta  .$ If there is a point $ (x,y) \in [0,1]^{2}$ such that $|f'_{\mathbf{i}}(x)|=|g'_{\mathbf{i}}(y)|$, then by bounded distortion property,
	$$c(\mathbf{i})\approx|f'_{\mathbf{i}}(x)|=|g'_{\mathbf{i}}(y)|\approx\beta_{2}(\mathbf{i}).$$
	Projecting these ellipses in the direction of the major axis, we  get an interval of length $\frac{\delta\beta_{1}(\mathbf{i})}{c(\mathbf{i})}  $.  The covering number $ N $ of the intersection of  $ \pi_{\mathbf{i}}(S_{\mathbf{i}}(C)) $ and the interval satisfies  
	$$N\lesssim\left( \frac{\frac{\delta\beta_{1}(\mathbf{i})}{c(\mathbf{i})}}{\delta}\right) ^{\dim_{\mathrm{A}}\pi_{\mathbf{i}}(C)+\varepsilon} =M_{2,\varepsilon}\left( \frac{\beta_{1}(\mathbf{i})}{c(\mathbf{i})}\right) ^{\dim_{\mathrm{A}}\pi_{\mathbf{i}}(C)+\varepsilon}\lesssim M_{2,\varepsilon}\left( \frac{d(\mathbf{i})}{c(\mathbf{i})}\right) ^{\dim_{\mathrm{A}}\pi_{\mathbf{i}}(C)+\varepsilon}.$$
	It follows that
	\begin{align*}
		N_{\delta}(S_{\mathbf{i}}(C)) &\lesssim  \left( \frac{c(\mathbf{i})}{\delta}\right) ^{s+\varepsilon} \left( \frac{d(\mathbf{i})}{c(\mathbf{i})}\right) ^{\dim_{\mathrm{A}}\pi_{\mathbf{i}}(C)+\varepsilon}\\
		&= \delta^{-s-\varepsilon}d(\mathbf{i})^{\dim_{\mathrm{A}}\pi_{\mathbf{i}}(C)+\varepsilon} c(\mathbf{i})^{s-\dim_{\mathrm{A}}\pi_{\mathbf{i}}(C)}\\
		&\lesssim\delta^{-s-\varepsilon}d(\mathbf{i})^{\dim_{\mathrm{A}}\pi_{\mathbf{i}}(C)} c(\mathbf{i})^{s-\dim_{\mathrm{A}}\pi_{\mathbf{i}}(C)}.\qquad(\text{by }d(\mathbf{i})^{\varepsilon}\leq1)
	\end{align*}
	Then by Assumption \ref{ass2} and $c(\mathbf{i})\leq d(\mathbf{i}),$ we know
	\begin{align*}
		d(\mathbf{i})^{\dim_{\mathrm{A}}\pi_{\mathbf{i}}(C)} c(\mathbf{i})^{s-\dim_{\mathrm{A}}\pi_{\mathbf{i}}(C)}
		&=d(\mathbf{i})^{\max\left\lbrace \overline{s}_{\mathbf{i}}(C),s_{\mathbf{i}}(F_{\emptyset})    \right\rbrace } c(\mathbf{i})^{s-\max\left\lbrace \overline{s}_{\mathbf{i}}(C),s_{\mathbf{i}}(F_{\emptyset})    \right\rbrace}\\
		&\qquad\cdot\left(\frac{c(\mathbf{i})}{d(\mathbf{i})} \right)^{\max\left\lbrace \overline{s}_{\mathbf{i}}(C),s_{\mathbf{i}}(F_{\emptyset})    \right\rbrace-\dim_{\mathrm{A}}\pi_{\mathbf{i}}(C)} \\
		&\leqslant d(\mathbf{i})^{\max\left\lbrace \overline{s}_{\mathbf{i}}(C),s_{\mathbf{i}}(F_{\emptyset})    \right\rbrace } c(\mathbf{i})^{s-\max\left\lbrace \overline{s}_{\mathbf{i}}(C),s_{\mathbf{i}}(F_{\emptyset})    \right\rbrace},
	\end{align*}
	completing the proof.
\end{proof}

When we consider the lower bound for $\lbd F_C$ we will need to work with sums over the $\delta$-stopping, rather than the zeta functions used in the upper bounds.  The next lemma allows us to control such sums. 

\begin{lemma}\label{lem 4.4}
	Let $ \delta\in(0,1] $. For all $ 0<s< \underline{s}_{1}  $, there exists a constant $L(s)>0$ such that 
	\begin{equation}\label{formula3.10}
		\sum_{\mathbf{i}\in\mathcal{I}_{\delta}} \underline{\Phi}^{s}_{1}(\mathbf{i})\gtrsim L(s).
	\end{equation}
	Similarly, for all $ 0<s< \underline{s}_{2}  $, we have
	$$ \sum_{\mathbf{i}\in\mathcal{I}_{\delta}} \underline{\Phi}^{s}_{2}(\mathbf{i})\gtrsim L(s).$$
\end{lemma}
\begin{proof}
	Write
	$$\alpha_{1}(\mathbf{i})=\min_{x\in[0,1]}|f'_{\mathbf{i}}(x)|\text{  ~~~and~~~ }\alpha_{2}(\mathbf{i})=\min_{y\in[0,1]}|g'_{\mathbf{i}}(y)|.$$
	Then by the bounded distortion property,
	$$	\sum_{\mathbf{i}\in\mathcal{I}_{\delta}} \underline{\Phi}^{s}_{1}(\mathbf{i})\approx\sum_{\mathbf{i}\in\mathcal{I}_{\delta}}\alpha_{1}(\mathbf{i})^{\underline{\gamma}_{1}}\alpha_{2}(\mathbf{i})^{s-\underline{\gamma}_{1}}.$$
	Since $s< \underline{s}_{1}  $, fix a sufficiently large $N$ such that 
	$$\sum_{\mathbf{i}\in\mathcal{I}^{N}}\alpha_{1}(\mathbf{i})^{\underline{\gamma}_{1}}\alpha_{2}(\mathbf{i})^{s-\underline{\gamma}_{1}}>1.$$
	For all $ \mathbf{i},\mathbf{j}\in\mathcal{I}^{*} $, by the chain rule, we know
	$$\alpha_{1}(\mathbf{i}\mathbf{j})\geqslant\alpha_{1}(\mathbf{i})\alpha_{1}(\mathbf{j})\text{ ~~~and~~~ }\alpha_{2}(\mathbf{i}\mathbf{j})\geqslant\alpha_{2}(\mathbf{i})\alpha_{2}(\mathbf{j}).$$
	It follows that for all $\mathbf{i}\in\mathcal{I}^{*}$, if $s\geqslant\underline{\gamma}_{1},$ then we have
	\begin{equation}\label{formula3.11}
		\sum_{\mathbf{j}\in\mathcal{I}^{N}}\alpha_{1}(\mathbf{i}\mathbf{j})^{\underline{\gamma}_{1}}\alpha_{2}(\mathbf{i}\mathbf{j})^{s-\underline{\gamma}_{1}}\geqslant \sum_{\mathbf{j}\in\mathcal{I}^{N}}\alpha_{1}(\mathbf{j})^{\underline{\gamma}_{1}}\alpha_{2}(\mathbf{j})^{s-\underline{\gamma}_{1}}\alpha_{1}(\mathbf{i})^{\underline{\gamma}_{1}}\alpha_{2}(\mathbf{i})^{s-\underline{\gamma}_{1}}\geqslant\alpha_{1}(\mathbf{i})^{\underline{\gamma}_{1}}\alpha_{2}(\mathbf{i})^{s-\underline{\gamma}_{1}}.
	\end{equation}
	Define
	$$\mathcal{I}_{N,\delta}=\left\lbrace \mathbf{i}_{1}\cdots\mathbf{i}_{m}:\forall k=1,...,m,\mathbf{i}_{k}\in\mathcal{I}^{N},\exists\mathbf{i}_{m+1}\in\mathcal{I}^{N} \text{ such that }c(\mathbf{i}_{1}\cdots\mathbf{i}_{m})\geqslant \delta>c(\mathbf{i}_{1}\cdots\mathbf{i}_{m}\mathbf{i}_{m+1}) \right\rbrace .$$
	Then repeating use (\ref{formula3.11}), it follows that 
	$$\sum_{\mathbf{i}\in \mathcal{I}_{N,\delta}}\alpha_{1}(\mathbf{i})^{\underline{\gamma}_{1}}\alpha_{2}(\mathbf{i})^{s-\underline{\gamma}_{1}}\geqslant1.$$
	Let $\mathbf{i}\in\mathcal{I}_{\delta}$, it follows that $\mathbf{i}=\mathbf{j}_{1}\mathbf{j}_2$ for some $\mathbf{j}_{1}\in \mathcal{I}_{N,\delta}$ and some $\mathbf{j}_{2}\in \mathcal{I}^{k}$ for some $k\in \left\lbrace 1,\cdots,N\right\rbrace .$ By the chain rule and $c' = \min_{i\in \mathcal{I}}\left\lbrace \min_{x\in[0,1]}|f'_{i}(x)|,\min_{y\in[0,1]}|g'_{i}(y)| \right\rbrace  ,$
	$$\alpha_{1}(\mathbf{j}_{1}\mathbf{j}_{2})^{\underline{\gamma}_{1}}\alpha_{2}(\mathbf{j}_{1}\mathbf{j}_{2})^{s-\underline{\gamma}_{1}}\geqslant\alpha_{1}(\mathbf{j}_{1})^{\underline{\gamma}_{1}}\alpha_{2}(\mathbf{j}_{1})^{s-\underline{\gamma}_{1}}\alpha_{1}(\mathbf{j}_{2})^{\underline{\gamma}_{1}}\alpha_{2}(\mathbf{j}_{2})^{s-\underline{\gamma}_{1}}\geqslant (c')^{sN}\alpha_{1}(\mathbf{j}_{1})^{\underline{\gamma}_{1}}\alpha_{2}(\mathbf{j}_{1})^{s-\underline{\gamma}_{1}}.$$
	Then 
	$$\sum_{\mathbf{i}\in \mathcal{I}_{\delta}}\alpha_{1}(\mathbf{i})^{\underline{\gamma}_{1}}\alpha_{2}(\mathbf{i})^{s-\underline{\gamma}_{1}}\geqslant (c')^{sN}\sum_{\mathbf{i}\in \mathcal{I}_{N,\delta}}\alpha_{1}(\mathbf{i})^{\underline{\gamma}_{1}}\alpha_{2}(\mathbf{i})^{s-\underline{\gamma}_{1}}\geqslant(c')^{sN}.$$
	Since $N$ only depends on $s$, we know there exists a constant $L(s)$ such that 
	$$\sum_{\mathbf{i}\in \mathcal{I}_{\delta}}\alpha_{1}(\mathbf{i})^{\underline{\gamma}_{1}}\alpha_{2}(\mathbf{i})^{s-\underline{\gamma}_{1}}\gtrsim L(s).$$
	For the case $s<\underline{\gamma}_{1}$, we just replace $\alpha_{2}(\mathbf{i})$ by $||g'_{\mathbf{i}}||_{\infty}$ and apply a similar argument.
\end{proof}

\subsection{Proof of Theorem \ref{thm4.1}}
\begin{proof}
	First, we prove the upper bound, that is,
	$$\overline{\dim}_{\mathrm{B}}F_{C}\leq\max\left\lbrace\overline{s}_{1},\overline{s}_{2}, \overline{\dim}_{\mathrm{B}}C\right\rbrace .$$
	Since $ F_{C}=\overline{\mathcal{O}} $ and the upper box dimension is stable under taking closures, we just need to estimate $\overline{\dim}_{\mathrm{B}}\mathcal{O} .$
	Let $ s> \max\left\lbrace\overline{s}_{1},\overline{s}_{2}, \overline{\dim}_{\mathrm{B}}C\right\rbrace,$ and fix $ \delta \in (0,1) $ and $ \varepsilon\in (0,1).$ Recall the definition of  $\mathcal{I}_{\delta},$
	$$\mathcal{I}_{\delta}=\left\lbrace \mathbf{i}=(i_{1},i_{2},\dots,i_{k})\in \mathcal{I}^{*}: c(\mathbf{i})<\delta\leq c(\overline{\mathbf{i}}) \right\rbrace .$$ 
	Then 
	\begin{align*}
		N_{\delta}\left( \mathcal{O}\right) &= N_{\delta}\left( \bigcup_{\mathbf{i}\in \mathcal{I}_{\delta}} S_{\mathbf{i}}(\mathcal{O})\cup\bigcup_{\substack{\mathbf{i}\in \mathcal{I}^{*}\cup\left\lbrace \omega  \right\rbrace \\ c(\mathbf{i})\geqslant\delta} } S_{\mathbf{i}}(C)\right)\\
		&\leq \sum_{\mathbf{i}\in \mathcal{I}_{\delta}}N_{\delta}\left( S_{\mathbf{i}}(\mathcal{O})\right) +\sum_{\substack{\mathbf{i}\in \mathcal{I}^{*}\cup\left\lbrace \omega  \right\rbrace \\ c(\mathbf{i})\geqslant\delta}}N_{\delta}\left( S_{\mathbf{i}}(C)\right).
	\end{align*}
	For the first term,
	\begin{align*}
		\sum_{\mathbf{i}\in \mathcal{I}_{\delta}}N_{\delta}\left( S_{\mathbf{i}}(\mathcal{O})\right) 
		&\leqslant \sum_{\mathbf{i}\in \mathcal{I}_{\delta}}N_{\frac{\delta}{d(\mathbf{i})}}\left( \pi_{\mathbf{i}}(\mathcal{O})\right)\qquad(\textup{since }c(\mathbf{i})<\delta)\\
		&\lesssim\sum_{\mathbf{i}\in \mathcal{I}_{\delta}}\left( \frac{d(\mathbf{i})}{\delta}\right) ^{\max\left\lbrace \overline{s}_{\mathbf{i}}(C), s_{\mathbf{i}}(F_{\emptyset})\right\rbrace +\varepsilon}\qquad(\text{by }(\ref{formula3.1})\text{ and }(\ref{formula3.8}))\\
		&\leq\delta^{-s-\varepsilon}\sum_{\mathbf{i}\in \mathcal{I}_{\delta}} d(\mathbf{i}) ^{\max\left\lbrace \overline{s}_{\mathbf{i}}(C), s_{\mathbf{i}}(F_{\emptyset})\right\rbrace}\delta ^{s-\max\left\lbrace \overline{s}_{\mathbf{i}}(C), s_{\mathbf{i}}(F_{\emptyset})\right\rbrace}\qquad(d(\mathbf{i})^{\varepsilon}\leqslant1)\\
		&\approx\delta^{-s-\varepsilon}\sum_{\mathbf{i}\in \mathcal{I}_{\delta}} d(\mathbf{i}) ^{\max\left\lbrace \overline{s}_{\mathbf{i}}(C), s_{\mathbf{i}}(F_{\emptyset})\right\rbrace}c(\mathbf{i}) ^{s-\max\left\lbrace \overline{s}_{\mathbf{i}}(C), s_{\mathbf{i}}(F_{\emptyset})\right\rbrace}\qquad(\text{using } (\ref{formula3.7}))\\
		&\leq \delta^{-s-\varepsilon}\Bigg( \sum_{\mathbf{i}\in \mathcal{I}_{\delta}} ||f'_{\mathbf{i}}||_{\infty}^{\max\left\lbrace \overline{s}_{1}(C), s_{1}(F_{\emptyset})\right\rbrace}||g'_{\mathbf{i}}||_{\infty}^{s-\max\left\lbrace \overline{s}_{1}(C), s_{1}(F_{\emptyset})\right\rbrace}\\
		&\qquad
		+\sum_{\mathbf{i}\in \mathcal{I}_{\delta}}||g'_{\mathbf{i}}||_{\infty}^{\max\left\lbrace \overline{s}_{2}(C), s_{2}(F_{\emptyset})\right\rbrace}||f'_{\mathbf{i}}||_{\infty}^{s-\max\left\lbrace \overline{s}_{2}(C), s_{2}(F_{\emptyset})\right\rbrace}\Bigg) \qquad(\text{by  the definition of } \mathcal{I}_{\delta})\\
		&\leqslant \delta^{-s-\varepsilon}\left( \sum_{n=1}^{\infty}\sum_{\mathbf{i}\in \mathcal{I}^{n}} ||f'_{\mathbf{i}}||_{\infty}^{\overline{\gamma}_{1}}||g'_{\mathbf{i}}||_{\infty}^{s-\overline{\gamma}_{1}}+\sum_{n=1}^{\infty}\sum_{\mathbf{i}\in \mathcal{I}^{n}} ||g'_{\mathbf{i}}||_{\infty}^{\overline{\gamma}_{2}}||f'_{\mathbf{i}}||_{\infty}^{s-\overline{\gamma}_{2}}\right) \\
		&\lesssim\delta^{-s-\varepsilon}.\qquad\left( \text{since }\overline{s}_{1}\text{ and }\overline{s}_{2} \text{ are the critical exponents of the zeta functions} \right)  \\
	\end{align*}
	For the second term, 
	\begin{align*}
		\sum_{\substack{\mathbf{i}\in \mathcal{I}^{*}\cup\left\lbrace \omega  \right\rbrace \\ c(\mathbf{i})\geqslant\delta}}N_{\delta}\left( S_{\mathbf{i}}(C)\right) 
		&\lesssim \sum_{\substack{\mathbf{i}\in \mathcal{I}^{*}\cup\left\lbrace \omega  \right\rbrace \\ c(\mathbf{i})\geqslant\delta}}\delta^{-s-\varepsilon}d(\mathbf{i}) ^{\max\left\lbrace \overline{s}_{\mathbf{i}}(C), s_{\mathbf{i}}(F_{\emptyset})\right\rbrace}c(\mathbf{i}) ^{s-\max\left\lbrace \overline{s}_{\mathbf{i}}(C), s_{\mathbf{i}}(F_{\emptyset})\right\rbrace}\qquad(\text{using }(\ref{formula3.9}))\\
		&\leq\delta^{-s-\varepsilon}\Bigg( \sum_{\substack{\mathbf{i}\in \mathcal{I}^{*}\cup\left\lbrace \omega  \right\rbrace \\ c(\mathbf{i})\geqslant\delta}} ||f'_{\mathbf{i}}||_{\infty}^{\max\left\lbrace \overline{s}_{1}(C), s_{1}(F_{\emptyset})\right\rbrace}||g'_{\mathbf{i}}||_{\infty}^{s-\max\left\lbrace \overline{s}_{1}(C), s_{1}(F_{\emptyset})\right\rbrace}\\
		&\qquad
		+\sum_{\substack{\mathbf{i}\in \mathcal{I}^{*}\cup\left\lbrace \omega  \right\rbrace \\ c(\mathbf{i})\geqslant\delta}} ||g'_{\mathbf{i}}||_{\infty}^{\max\left\lbrace \overline{s}_{2}(C), s_{2}(F_{\emptyset})\right\rbrace}||f'_{\mathbf{i}}||_{\infty}^{s-\max\left\lbrace \overline{s}_{2}(C), s_{2}(F_{\emptyset})\right\rbrace}\Bigg) \\		
		&\leqslant \delta^{-s-\varepsilon}\left( \sum_{n=1}^{\infty}\sum_{\mathbf{i}\in \mathcal{I}^{n}} ||f'_{\mathbf{i}}||_{\infty}^{\overline{\gamma}_{1}}||g'_{\mathbf{i}}||_{\infty}^{s-\overline{\gamma}_{1}}+\sum_{n=1}^{\infty}\sum_{\mathbf{i}\in \mathcal{I}^{n}} ||g'_{\mathbf{i}}||_{\infty}^{\overline{\gamma}_{2}}||f'_{\mathbf{i}}||_{\infty}^{s-\overline{\gamma}_{2}}\right) \\
		&\lesssim\delta^{-s-\varepsilon}.\qquad\left( \text{since }\overline{s}_{1}\text{ and }\overline{s}_{2} \text{ are the critical exponents of the zeta functions} \right)  
	\end{align*}
	Consequently,
	$$	N_{\delta}\left( \mathcal{O}\right)
	\lesssim\delta^{-s-\varepsilon}$$
	and this implies
	$$\overline{\dim}_{\mathrm{B}}\mathcal{O}\leq s+\varepsilon$$ and letting $ \varepsilon \rightarrow 0$ gives
	$$ \overline{\dim}_{\mathrm{B}}\mathcal{O}\leqslant\max\left\lbrace\overline{s}_{1},\overline{s}_{2}, \overline{\dim}_{\mathrm{B}}C\right\rbrace  .$$
	
	Finally, we prove the lower bound, that is,
	$$\max\left\lbrace\underline{s}_{1},\underline{s}_{2}, \underline{\dim}_{\mathrm{B}}C\right\rbrace\leq\underline{\dim}_{\mathrm{B}}\mathcal{O}.$$
	Since the lower box dimension is monotone and stable under taking closures, it is sufficient to show that $\max\left\lbrace\underline{s}_{1},\underline{s}_{2}\right\rbrace\leq\underline{\dim}_{\mathrm{B}}\mathcal{O}$.
	Without loss generality, assume that $\underline{s}_{1}\geqslant\underline{s}_{2}$.
	For sufficiently small $ \varepsilon $ and $0< s<\underline{s}_{1}.$ 
	Fix $ \delta\in(0,1] $, and let $ U $ be any closed square of side length $ \delta $ and 
	$$M=\min\left\lbrace n\in\mathbb{N}:n\geqslant\dfrac{1}{c'} +2\right\rbrace ,$$
	where $c' = \min_{i\in \mathcal{I}}\left\lbrace \min_{x\in[0,1]}|f'_{i}(x)|,\min_{y\in[0,1]}|g'_{i}(y)| \right\rbrace   .$
	$ U $ can intersect at most $ M^2 $ of the sets $ \left\lbrace S_{\mathbf{i}}(\mathcal{O})\right\rbrace_{\mathbf{i}\in \mathcal{I}_{\delta}}  $ for all $\mathbf{i}\in \mathcal{I}_{\delta}  $. It implies 
	$$\sum_{\mathbf{i}\in \mathcal{I}_{\delta}}N_{\delta}(S_{\mathbf{i}}(\mathcal{O}))\leqslant M^2N_{\delta} \left( \bigcup_{\mathbf{i}\in \mathcal{I}_{\delta}}S_{\mathbf{i}}(\mathcal{O})\right) \leq M^2N_{\delta}(\mathcal{O}).$$
	It yields
	\begin{align*}
		N_{\delta}(\mathcal{O}) 
		&\geq \dfrac{1}{M^{2}}\sum_{\mathbf{i}\in\mathcal{I}_{\delta}}	N_{\delta}(S_{\mathbf{i}}(\mathcal{O}))\\
		&\approx\dfrac{1}{M^{2}}\sum_{\mathbf{i}\in\mathcal{I}_{\delta}}	N_{\frac{\delta}{d(\mathbf{i})}}(\pi_{\mathbf{i}}(\mathcal{O}))\qquad(\text{by }c(\mathbf{i})<\delta)\\
		&\gtrsim\sum_{\mathbf{i}\in\mathcal{I}_{\delta}}\left( \dfrac{d(\mathbf{i})}{\delta}\right) ^{\max\left\lbrace \underline{s}_{\mathbf{i}}(C), s_{\mathbf{i}}(F_{\emptyset})\right\rbrace-\varepsilon}\qquad(\text{by }(\ref{formula3.2})\text{ and }(\ref{formula3.8}))\\
		&\geqslant\delta^{-s+\varepsilon}\sum_{\mathbf{i}\in\mathcal{I}_{\delta}}d(\mathbf{i})^{\max\left\lbrace \underline{s}_{\mathbf{i}}(C), s_{\mathbf{i}}(F_{\emptyset})\right\rbrace}\delta^{s-\max\left\lbrace \underline{s}_{\mathbf{i}}(C), s_{\mathbf{i}}(F_{\emptyset})\right\rbrace}\qquad(\text{since }d_{\mathbf{i}}^{-\varepsilon}\geqslant1)\\
		&\approx\delta^{-s+\varepsilon}\sum_{\mathbf{i}\in\mathcal{I}_{\delta}}d(\mathbf{i})^{\max\left\lbrace \underline{s}_{\mathbf{i}}(C), s_{\mathbf{i}}(F_{\emptyset})\right\rbrace}c(\mathbf{i})^{s-\max\left\lbrace \underline{s}_{\mathbf{i}}(C), s_{\mathbf{i}}(F_{\emptyset})\right\rbrace}\qquad(\text{using }(\ref{formula3.7}))
	\end{align*}
	We now claim for all $\mathbf{i}\in\mathcal{I}^{*},$ we have
	$$d(\mathbf{i})^{\max\left\lbrace \underline{s}_{\mathbf{i}}(C), s_{\mathbf{i}}(F_{\emptyset})\right\rbrace}c(\mathbf{i})^{s-\max\left\lbrace \underline{s}_{\mathbf{i}}(C), s_{\mathbf{i}}(F_{\emptyset})\right\rbrace}\geqslant ||f'_{\mathbf{i}}||_{\infty}^{\underline{\gamma}_{1}}||g'_{\mathbf{i}}||_{\infty}^{s-\underline{\gamma}_{1}}.$$
	It is trivial if $||f'_{\mathbf{i}}||_{\infty}\geqslant ||g'_{\mathbf{i}}||_{\infty}$ and so we assume that $||g'_{\mathbf{i}}||_{\infty}\geqslant ||f'_{\mathbf{i}}||_{\infty}.$ Then
	\begin{align*}
	||g'_{\mathbf{i}}||_{\infty}^{\underline{\gamma}_{2}}||f'_{\mathbf{i}}||_{\infty}^{s-\underline{\gamma}_{2}}
		&=||f'_{\mathbf{i}}||_{\infty}^{\underline{\gamma}_{1}}||g'_{\mathbf{i}}||_{\infty}^{s-\underline{\gamma}_{1}}\frac{||g'_{\mathbf{i}}||_{\infty}^{\underline{\gamma}_{2}}}{||f'_{\mathbf{i}}||_{\infty}^{\underline{\gamma}_{1}}}\frac{||f'_{\mathbf{i}}||_{\infty}^{s-\underline{\gamma}_{2}}}{||g'_{\mathbf{i}}||_{\infty}^{s-\underline{\gamma}_{1}}}\\
		&=||f'_{\mathbf{i}}||_{\infty}^{\underline{\gamma}_{1}}||g'_{\mathbf{i}}||_{\infty}^{s-\underline{\gamma}_{1}}\left( \frac{||g'_{\mathbf{i}}||_{\infty}}{||f'_{\mathbf{i}}||_{\infty}}\right) ^{\underline{\gamma}_{1}+\underline{\gamma}_{2}-s}\\
		&\geqslant ||f'_{\mathbf{i}}||_{\infty}^{\underline{\gamma}_{1}}||g'_{\mathbf{i}}||_{\infty}^{s-\underline{\gamma}_{1}}.\qquad(\text{using Lemma }\ref{lem 3.2}\text{ and }s\leq \underline{s}_{1})
	\end{align*}
	It follows that 
	\begin{align*}
		N_{\delta}(\mathcal{O}) 
		&\gtrsim\delta^{-s+\varepsilon}\sum_{\mathbf{i}\in\mathcal{I}_{\delta}}||f'_{\mathbf{i}}||_{\infty}^{\underline{\gamma}_{1}}||g'_{\mathbf{i}}||_{\infty}^{s-\underline{\gamma}_{1}}\\
		&\gtrsim \delta^{-s+\varepsilon}L(s).\qquad(\text{by }(\ref{formula3.10}))
	\end{align*}
	This proves that $ \underline{\dim}_{\mathrm{B}}\mathcal{O}\geq s- \varepsilon.$ Letting  $ \varepsilon\rightarrow 0 $ gives $\underline{\dim}_{\mathrm{B}}\mathcal{O}\geq \underline{s}_{1}$. Thus $$\max\left\lbrace\underline{s}_{1},\underline{s}_{2}, \underline{\dim}_{\mathrm{B}}C\right\rbrace\leq\underline{\dim}_{\mathrm{B}}\mathcal{O},$$
	completing the proof. 
\end{proof}

\section*{AI declaration}

AI was not used in this project apart from to generate  the python code used to produce the images in Figure \ref{fig:1}.

\end{document}